\documentclass[11pt,reqno]{amsart}

\usepackage{etoolbox}
\makeatletter
\renewcommand{\@secnumfont}{\bfseries}
\patchcmd{\@settitle}{\uppercasenonmath\@title}{}{}{}
\patchcmd{\section}{\scshape}{\bfseries}{}{}
\patchcmd{\maketitle}{\uppercasenonmath\shorttitle}{}{}{}
\patchcmd{\maketitle}
  {\@nx\MakeUppercase{\the\toks@}}
  {\the\toks@}
  {}{}
\makeatother

\usepackage[T1]{fontenc}
\usepackage[utf8]{inputenc}
\usepackage{lmodern}
\usepackage[a4paper,margin=1in]{geometry}
\usepackage{amsmath,amssymb,amsthm,mathtools}
\usepackage{enumitem}
\usepackage[nopatch=footnote]{microtype}
\usepackage{xcolor}
\usepackage[
  colorlinks=true,
  linkcolor=blue,
  citecolor=magenta,
  urlcolor=magenta,
  filecolor=cyan
]{hyperref}

\theoremstyle{plain}
\numberwithin{equation}{section}
\newtheorem{theorem}{Theorem}[section]
\newtheorem{lemma}[theorem]{Lemma}
\newtheorem{definition}[theorem]{Definition}

\newtheorem{proposition}[theorem]{Proposition}
\newtheorem{example}[theorem]{Example}
\newtheorem{remark}[theorem]{Remark}
\setlist[enumerate]{leftmargin=2em,itemsep=2pt,topsep=4pt}
\allowdisplaybreaks[1]
\title{Observability inequalities for heat equations with critical log-type Hausdorff content}
\author{Shiyu Xie}

\begin{document}

\begin{abstract}
We study observability inequalities for the Dirichlet heat equation with
real-analytic variable coefficients on a smooth bounded connected domain
$\Omega\subset\mathbb{R}^d$, $d\geq1$. We measure compact observation sets
$E\subset\Omega$ by the log-type Hausdorff content associated with the
gauge function $h_\beta(r)=r^{d-1}(\log\frac{1}{r})^{-\beta}$,
$0<r\leq e^{-1}$. For the Dirichlet Laplacian, Huang, Wang, and Wang \cite{HWW}
showed that $\beta=\frac{1}{2}$ is the critical scale in one
dimension, while their higher-dimensional observability result
was obtained with $\beta=\frac{3}{2}$.
We prove that if $\beta>\frac{1}{2}$ and $E$ has positive
$h_\beta$-Hausdorff content, then the heat equation is observable from $E$
for every $T>0$.
\end{abstract}

\maketitle

\section{Introduction and main results}\label{sec1}

\subsection{Background and motivation}
Observability inequalities for the Dirichlet heat equation have been extensively studied. For any nonempty open set $E\subset\Omega$, the observability inequality follows from global Carleman estimates \cite{FuLuZhang2019,FursikovImanuvilov1996} and can also be proved by the Lebeau-Robbiano spectral method \cite{LebeauRobbiano}.
On bounded convex domains, Phung and Wang \cite{phung2013observability} extended this estimate to heat equations with spacetime-dependent lower-order terms. Apraiz and Escauriaza \cite{ApraizEscauriaza2013} obtained an observability inequality on $E\times(0,T)$ for every measurable set $E\subset\Omega$ of positive measure. Subsequently, Apraiz, Escauriaza, Wang, and Zhang \cite{ApraizEtAl2014} established the corresponding estimate on any measurable subset of $\Omega\times(0,T)$ of positive measure. Similar estimates also hold for linear parabolic equations with analytic coefficients \cite{EscauriazaMontanerZhang2015,EscauriazaMontanerZhang2017}. For heat equations with bounded real-valued spacetime potentials, Zhu \cite{zhu2026observability} proved observability from any measurable space-time set of positive measure on bounded intervals, and Wang and Zhang \cite{WangZhang2026} extended the result to bounded $C^2$ domains in any dimension.

On $\mathbb{R}^d$, Egidi and Veseli\'{c} \cite{egidi2018sharp} and Wang, Wang, Zhang, and Zhang \cite{WangWangZhangZhang2019} independently showed that the free heat equation is observable from a measurable set $E$ if and only if $E$ is thick. For further extensions of this thickness criterion, see \cite{bombach2023observability,gallaun2020sufficient}, and for a related
spectral inequality on thick sets, see \cite{lebeau2019spectral}. For observability results on the fractional heat equation, see \cite{alphonse2020smoothing,koenig2020lack}. Observability has also been studied for heat equations with time-independent lower-order terms \cite{LeBalchMartin2025,su2025quantitative,Zhu2026Spectral} and with spacetime-dependent lower-order terms \cite{duan2020observability,wang2023analyticity,WangZhang2026}.

When $E$  has zero Lebesgue measure, we seek an observability inequality of the form
\begin{equation}\label{eq1.1}
\|u(T,\cdot)\|_{L^2(\Omega)}
\leq
C_{obs}
\int_0^T\sup_{x\in E}|u(t,x)|\mathrm{d}t.  
\end{equation}
Using the propagation of smallness estimate for gradients in \cite{LogunovicmMalinnikova2018}, Burq and Moyano \cite{BurqMoyano} established \eqref{eq1.1} on compact $d$-dimensional $W^{2,\infty}$
manifolds with Lipschitz metrics whenever the observation set has
positive $(d-\varepsilon)$-dimensional Hausdorff content for sufficiently small $\varepsilon>0$.
Green et al. \cite{GreenEtAl2025} proved that the Dirichlet heat equation on a bounded $C^1$ domain $\Omega\subset\mathbb{R}^d$ is observable from every measurable set $E\subset\Omega$ with $\dim_{\mathrm{H}}E>d-1$, and their proof relies on Malinnikova's propagation of smallness estimate for solutions of generalized Cauchy-Riemann systems \cite{malinnikova2004propagation}. 
See \cite{LogunovMalinnikova2020,LogunovicmMalinnikova2018} for propagation of smallness for elliptic equations and \cite{BurqMoyano2025,LeBalchMartin2025} for related spectral inequalities on $\mathbb{R}^d$.

Positive $(d-1)$-dimensional Hausdorff content alone does not imply
observability. Huang, Wang, and Wang \cite{HWW} studied observability
for the heat equation at this critical dimension using the logarithmic
gauges
$$
F_{\alpha,\beta}(r)
=
r^{d-1}
\left(\log\frac{1}{r}\right)^{-\beta}
\left(\log\log\frac{1}{r}\right)^{-\alpha},
\qquad 0<r\leq e^{-3}.
$$
When $d=1$, they proved that the Dirichlet heat equation on $(0,L)$
is observable in every positive time from sets of positive
$F_{\alpha,\beta}$-Hausdorff content with $\beta=\frac{1}{2}$ and
$\alpha>\frac{3}{2}$
\cite[Theorem 2.1(i)]{HWW}. For every $\varepsilon>0$, they also
constructed a nonobservable set of positive
$F_{0,\frac{1}{2+\varepsilon}}$-Hausdorff content
\cite[Theorem 2.1(ii)]{HWW}. Thus $\beta=\frac{1}{2}$ is the critical exponent of the first
logarithmic factor.

For $d\ge 2$, they obtained the corresponding observability result on bounded
smooth domains for compact sets of positive $F_{\alpha,\beta}$-Hausdorff content
with $\beta=\frac{3}{2}$ and $\alpha>\frac{5}{2}$
\cite[Theorem 2.9]{HWW}. This condition is satisfied by certain compact sets of Hausdorff
dimension exactly $d-1$ \cite[Remark 2.10]{HWW}.
Their slicing argument requires a comparison between Hausdorff content
and capacity, which leads to stronger assumptions on the logarithmic
exponents than in dimension one \cite[Remark 2.13(ii)]{HWW}.

In this paper, we study observability for Dirichlet heat equations with real-analytic variable coefficients in every dimension $d\geq1$. We consider compact observation sets $E\subset\subset\Omega$ of positive $h_\beta$-Hausdorff content, where
$$
h_\beta(r)
=
r^{d-1}\left(\log\frac{1}{r}\right)^{-\beta},
\qquad 0<r\leq e^{-1}.
$$
We establish a spectral inequality for every $\beta>0$ in
Theorem \ref{th3.1}.
Combining the $L^2$ spectral inequality with the decay of the
high-frequency part of the solution, we obtain
the observability inequality in Theorem \ref{th1.1} for every $T>0$ and $\beta>\frac{1}{2}$. The same sufficient condition $\beta>\frac{1}{2}$ yields observability in every dimension $d\geq1$. We also give explicit short-time upper bounds for the observability constant in Remark \ref{re1.3}. In both one and higher dimensions, we extend the operator setting of \cite{HWW} from the Dirichlet Laplacian to divergence-form operators with real-analytic variable coefficients.

\subsection{Setting and main results}

Let $\Omega\subset\mathbb{R}^d$, $d\geq1$, be a bounded connected domain
with $C^\infty$ boundary $\partial\Omega$. Given $f\in L^2(\Omega)$, consider the following heat equation
\begin{equation}\label{eq1.2}
	\begin{cases}
		\partial_t u(t,x)
		=\operatorname{div}\left(A(x)\nabla u(t,x)\right) ,
		& t>0,\quad x\in\Omega,\\
		u(t,x)=0,
		& t>0,\quad x\in\partial\Omega,\\
		u(0,\cdot)=f,
		& \text{in }L^2(\Omega).
	\end{cases}
\end{equation}
The coefficient matrix
$A(x)=[a_{ij}(x)]_{1\leq i,j\leq d}$ is real symmetric and satisfies
\begin{equation}\label{eq1.3}
	\kappa|\xi|^2
	\leq A(x)\xi\cdot\xi
	\leq \kappa^{-1}|\xi|^2,
	\qquad x\in\Omega,\quad \xi\in\mathbb{R}^d,
\end{equation}
for some $\kappa\in(0,1)$.
Assume that $A$ extends real analytically to an open neighbourhood
of $\overline\Omega$. By compactness of $\overline\Omega$, there
exist constants $M_A,R_A>0$ such that
\begin{equation}\label{eq1.4}
	\|\partial^\alpha A\|_{L^\infty(\Omega)}
	\leq M_A R_A^{-|\alpha|}\alpha!,
	\qquad \alpha\in\mathbb{N}_0^d.
\end{equation}

Let
\begin{equation}\label{eq1.5}
	H_A=-\operatorname{div}(A\nabla)
\end{equation}
be the positive self-adjoint Dirichlet operator in $L^2(\Omega)$
associated with the quadratic form
$\int_\Omega A\nabla v\cdot\overline{\nabla v}\mathrm{d} x$
on $H_0^1(\Omega)$. Let $\{e^{-tH_A}:{t\geq0}\}$ denote the heat semigroup generated by $-H_A$ on $L^2(\Omega)$. For each $f\in L^2(\Omega)$, the  solution of \eqref{eq1.2}
with initial value $f$ is given by
$$
u(t)=e^{-tH_A}f,\qquad t\geq0.
$$

The eigenvalues $(\lambda_j)_{j\geq1}$ of $H_A$, counted with
multiplicity, satisfy
$$
0<\lambda_1\leq\lambda_2\leq\cdots\longrightarrow\infty.
$$
Let $(\varphi_j)_{j\geq1}$ be a corresponding real-valued
orthonormal eigenbasis in $L^2(\Omega)$, with
\begin{equation}\label{eq1.6}
  H_A\varphi_j=\lambda_j\varphi_j.
\end{equation}
For $\lambda>0$ and $f\in L^2(\Omega)$, define the spectral projector by
\begin{equation}\label{eq1.7}
	\Pi_\lambda f
	:=
	\sum_{\lambda_j\leq\lambda}
	(f,\varphi_j)_{L^2(\Omega)}\varphi_j.
\end{equation}
Throughout, functions in $\operatorname{Ran}\Pi_\lambda$
and heat solutions at positive times are identified with
their continuous representatives in $\Omega$.

For $d\geq1$ and $\beta>0$, define the gauge function
\begin{equation}\label{eq1.8}
	h_\beta(r):
	=r^{d-1}\left(\log\frac{1}{r}\right)^{-\beta},
	\qquad 0<r\leq e^{-1}.
\end{equation}
Then $h_\beta$ is continuous and strictly
increasing on $(0,e^{-1}]$. For
$E\subset\mathbb{R}^d$, the associated Hausdorff content is
\begin{equation}\label{eq1.9}
	\mathcal{C}_{h_\beta}(E)
	:=
	\inf\left\{
	\sum_{j=1}^{\infty} h_\beta(\operatorname{diam}B_j):
	E\subset\bigcup_{j=1}^{\infty} B_j
	\right\},
\end{equation}
where $B_j$, $j=1,2,\ldots$, are open balls in $\mathbb{R}^d$
satisfying $\operatorname{diam}B_j\leq e^{-1}$.
For $0<t\leq1$ and $0<r\leq e^{-1}$, we have
\begin{equation}\label{eq1.10}
  h_\beta(tr)
  =t^{d-1}r^{d-1}\left( \log\frac{1}{r}+\log\frac{1}{t}\right) ^{-\beta}
  \leq t^{d-1}h_\beta(r).
\end{equation}
If $\{B_j\}$ is an admissible cover of $E$, then $\{x_0+tB_j\}$ is an
admissible cover of $x_0+tE$. Applying \eqref{eq1.10} to the diameters
and taking the infimum over covers gives
\begin{equation}\label{eq1.11}
  \mathcal{C}_{h_\beta}(x_0+tE)
  \leq t^{d-1}\mathcal{C}_{h_\beta}(E),
  \qquad x_0\in\mathbb{R}^d,\quad 0<t\leq1.
\end{equation}

We now state the observability theorem.

\begin{theorem}
	\label{th1.1}
	Assume that $\Omega$ and $A$ satisfy the above assumptions.
	Let $\beta>\frac{1}{2}$ and $\rho>0$, and let
	$$
	E\subset\Omega_\rho:=
	\{x\in\Omega:\operatorname{dist}(x,\partial\Omega)\geq\rho\}
	$$
	be compact with
	\begin{equation}\label{eq1.12}
		m:=\mathcal{C}_{h_\beta}(E)>0.
	\end{equation}
	Then for every $T>0$, there exists a finite constant	
    $
	C_{obs}=
	C_{obs}(T,d,\Omega,A,\rho,\beta,m)
	>0
	$
	such that
	\begin{equation}\label{eq1.13}
		\|e^{-TH_A}f\|_{L^2(\Omega)}
		\leq
		C_{obs}
		\int_0^T
		\sup_{x\in E}|e^{-tH_A}f(x)|\mathrm{d} t,
		\qquad f\in L^2(\Omega).
	\end{equation}
\end{theorem}

\begin{remark}\label{re1.2}
	For the one-dimensional heat equation associated with the
	Dirichlet Laplacian, Huang, Wang, and
	Wang \cite[Theorem 2.1]{HWW} identified $\frac{1}{2}$ as
	the critical value of the first logarithmic exponent.
	Their higher-dimensional result assumes positive
	$F_{\alpha,\beta}$-Hausdorff content with
	$\beta=\frac{3}{2}$ and $\alpha>\frac{5}{2}$ \cite[Theorem 2.9]{HWW}. For heat equations with real-analytic variable coefficients, Theorem \ref{th1.1} gives observability from compact sets of positive $h_\beta$-Hausdorff content for every $\beta>\frac{1}{2}$. In higher dimensions, this improves the sufficient condition $\beta=\frac{3}{2}$ in \cite{HWW}; in dimension one, it extends the operator setting beyond the Dirichlet Laplacian considered in \cite{HWW}. However, our argument does not cover the endpoint $\beta=\frac{1}{2}$.
\end{remark}

\begin{remark}
\label{re1.3}
	Under the assumptions of Theorem \ref{th1.1}, for
	$0<T\leq1$ one can choose the observability constant in
	\eqref{eq1.13} so that
	\begin{equation}\label{eq1.14}
		\log C_{obs}
		\leq
		\begin{cases}
			C\left(1+T^{-\frac{1}{2\beta-1}}\right),
			&\frac{1}{2}<\beta<1,\\
			C\left(
			1+T^{-1}[\log(e+T^{-1})]^4
			\right),
			&\beta=1,\\
			C(1+T^{-1}),
			&\beta>1.
		\end{cases}
	\end{equation}
	Here $C$ depends only on $d,\Omega,A,\rho,\beta,m$,
	and is independent of $T$ and $f$.
\end{remark}

\subsection{Proof strategy and comparison with the approach of
\texorpdfstring{\cite{HWW}}{[HWW]}}

Huang, Wang, and Wang \cite{HWW} derived a log-type Remez inequality
from a Cartan-type estimate for polynomial sublevel sets. This inequality yields quantitative propagation of smallness for analytic functions in one dimension. To extend this estimate to higher dimensions, they sought a suitable slicing theorem. However, they did not obtain such a theorem at the scale of log-type Hausdorff contents. Instead, they used a capacity-based slicing theorem from fractal geometry. This required a quantitative relation between Hausdorff contents and capacities. The passage from Hausdorff content to capacity changes the logarithmic exponents from
$(\alpha,\beta)$ to $(\alpha-1-\varepsilon,\beta-1)$ for small
$\varepsilon>0$. Thus, they took $\beta=\frac{3}{2}$ to apply the
one-dimensional estimate with exponent $\frac{1}{2}$. The condition
$\alpha>\frac{5}{2}$ ensures convergence of the series in their
Lebeau-Robbiano iteration. The gap between Hausdorff contents and
capacities thus leads to weaker observability results in higher dimensions than in one dimension.

In Section \ref{sec2}, we directly estimate the log-type Hausdorff content of sublevel sets of holomorphic functions on real balls. Our proof relies on local density estimates for the zero divisor, a dyadic decomposition of the density levels, and a covering argument.
In higher dimensions, this avoids the loss of logarithmic
exponents incurred in passing from Hausdorff content to capacity. The resulting Cartan-type estimate yields a Remez-type inequality. In Section \ref{sec3}, we use elliptic lifting to obtain local holomorphic extensions of spectral sums. We then use a spectral inequality on an interior ball to control their Bernstein indices. With these estimates and the Remez-type inequality, we establish the spectral inequality in Theorem \ref{th3.1}. In Section \ref{sec4}, we employ the Lebeau-Robbiano strategy, together with the spectral inequality, to prove Theorem \ref{th1.1}. It is in this step that the condition $\beta>\frac{1}{2}$ is required.

\subsection{Acknowledgments}

The author would like to thank Professor Ming Wang for suggesting the
research problem and for some helpful discussions. This work was partially supported by the National Natural Science Foundation of China (No. 12571260) and the Natural Science Foundation of Hunan Province (No. 2026JJ20012).

During the preparation of this manuscript, the author used generative
AI tools for exploratory discussions about the proof of Theorem \ref{th2.1} and for assistance in organizing and polishing
the exposition. The author thoroughly rewrote and reviewed the
relevant material, independently verified the mathematical arguments,
and takes full responsibility for the final manuscript.

\maketitle

\section{A Cartan-type estimate on real balls}
\label{sec2}

In this section, we establish a Cartan-type estimate on real balls
for holomorphic functions. From this estimate, we derive a Remez-type
inequality on sets of positive log-type Hausdorff content. This
inequality is used to prove the spectral inequality in
Section \ref{sec3}.

For $r>0$, set
$$
\mathbb{B}_r:=\{z\in\mathbb{C}^d:|z|<r\},
\qquad
B_r:=\mathbb{B}_r\cap\mathbb{R}^d.
$$
The main result of this section is the following theorem.

\begin{theorem}
	\label{th2.1}
	Let $d\geq1$ and $F\not\equiv0$ be holomorphic in $\mathbb{B}_8$ with
	$\sup_{\mathbb{B}_8}|F|<\infty$.
	Define the Bernstein index of $F$ by
	\begin{equation}\label{eq2.1}
		N(F)=1+\log\frac{\sup_{\mathbb{B}_8}|F|}{\sup_{B_1}|F|}.
	\end{equation}
	For $a\geq0$, define the sublevel set
	\begin{equation}\label{eq2.2}
		S_a(F)
		=
		\{x\in B_{\frac{1}{2}}:|F(x)|\leq e^{-a}\sup_{B_1}|F|\}.
	\end{equation}
	Write $N=N(F)$. For every $\beta>0$ and $a>0$, we have
	\begin{equation}\label{eq2.3}
		\mathcal{C}_{h_\beta}(S_a(F))
		\leq
		C_{d,\beta}
		\begin{cases}
			\min\{1,Na^{-\beta}\},
			&0<\beta<1,\\
			\min\{1,N[\log(e+N)]^2a^{-1}\},
			&\beta=1,\\
			\min\left\{1,\left(\frac{N}{a}\right)^\beta\right\},
			&\beta>1.
		\end{cases}
	\end{equation}
	In particular, if $E\subset B_{\frac{1}{2}}$ satisfies
	$\mathcal{C}_{h_\beta}(E)\geq m>0$, then $\sup_E|F|>0$ and
	\begin{equation}\label{eq2.4}
		\log\frac{\sup_{B_1}|F|}{\sup_E|F|}
		\leq
		C_{d,\beta}m^{-\frac{1}{\beta}}
		\begin{cases}
			N^{\frac{1}{\beta}},
			&0<\beta<1,\\
			N[\log(e+N)]^2,
			&\beta=1,\\
			N,
			&\beta>1.
		\end{cases}
	\end{equation}
\end{theorem}

The rest of this section is devoted to its proof. We fix $F$ as in Theorem \ref{th2.1} and set
$K=\overline{B_{\frac{1}{2}}}$ and $r_*=\frac{1}{64}$.
For $r>0$, define
$$
U_r(K)=
\{z\in\mathbb{C}^d:\operatorname{dist}(z,K)<r\}.
$$
The set $K$ is compact and convex. The positive constants $C_d$
and $C_{d,\beta}$ may change from line to line and depend only on
$d$ and $(d,\beta)$, respectively.

\subsection{The Riesz measure and the zero divisor}

Set
$$
 v(z):=\log\frac{\sup_{\mathbb{B}_8}|F|}{|F(z)|},\qquad z\in\mathbb{B}_8,
$$
with $v=+\infty$ at the zeros of $F$. By \eqref{eq2.1} and \eqref{eq2.2},
$$
 S_a(F)=\{x\in B_{\frac{1}{2}}:v(x)\geq a+N-1\},\qquad a\geq0 .
$$
Since $|F(z)|\leq \sup_{\mathbb{B}_8}|F|$ and $\log|F|$ is subharmonic,
$v$ is nonnegative and superharmonic on $\mathbb{B}_8$.

Writing $z_j=x_j+iy_j$, we use the Euclidean Laplacian
$$
\Delta=\sum_{j=1}^d
\left(\partial_{x_j}^2+\partial_{y_j}^2\right).
$$
For each ball $D\subset\subset\mathbb{B}_8$, let $G_D$ be the positive
Dirichlet Green kernel of $-\Delta$ on $D$, normalized by
$-\Delta_z G_D(z,\zeta)=\delta_\zeta$, where $\delta_\zeta$ denotes the unit Dirac measure at $\zeta$.
The Riesz decomposition theorem
\cite[Chapter 4, Theorem 4.4.1]{ArmitageGardiner2001} gives
\begin{equation}\label{eq2.5}
v(z)=H_D(z)+\int_D G_D(z,\zeta)\mathrm{d}\mu(\zeta),
\qquad z\in D,
\end{equation}
where $H_D$ is harmonic on $D$ and $0\leq H_D\leq v$.
With this normalization, the measure in the Green potential is
\begin{equation}\label{eq2.6}
\mu=-\Delta v=\Delta\log|F|\geq0,
\end{equation}
in the sense of distributions on $\mathbb{B}_8$. To estimate the Green potential, we relate $\mu$ to the Euclidean measure of the zero divisor of $F$.

\begin{definition}\label{de2.2}
Let $\mathcal{Z}_F:=\{z\in\mathbb{B}_8:F(z)=0\}$.
If $\mathcal{Z}_F\neq\varnothing$, then it is a complex analytic
hypersurface when $d\geq2$, and a discrete set of points when $d=1$.
Denote its irreducible components by $Z_\alpha$.
\begin{enumerate}
	\item \textbf{Zero divisor.}
	The zero divisor of $F$ is the locally finite formal sum
	$$
	Z_F:=\sum_\alpha m_\alpha Z_\alpha,
	$$
	where $m_\alpha$ is the order of vanishing of $F$ at any smooth
	point of $Z_\alpha$ that lies on no other component
	\cite[Chapter II, Definition (6.7)(a)--(c)]{Demailly}.
\item \textbf{Integration current.}
Let $Z_{\alpha,\mathrm{reg}}$ denote the smooth part of $Z_\alpha$.
For each smooth, compactly supported $(d-1,d-1)$-form $\eta$
on $\mathbb{B}_8$, the current of integration over $Z_\alpha$
\cite[Chapter III, (2.5)]{Demailly} is defined by
$$
\langle[Z_\alpha],\eta\rangle
:=\int_{Z_{\alpha,\mathrm{reg}}}\eta.
$$
The integration current of the zero divisor $Z_F$ is
$[Z_F]:=\sum_\alpha m_\alpha[Z_\alpha]$. Thus
$$
\langle[Z_F],\eta\rangle
=\sum_\alpha m_\alpha\int_{Z_{\alpha,\mathrm{reg}}}\eta .
$$
\item\textbf{Euclidean measure.}
For each Borel set $U\subset\mathbb{B}_8$, define the Euclidean measure of $Z_F$ by
$$
 \mu_F(U):=\sum_\alpha m_\alpha
 \mathcal{H}^{2d-2}(U\cap Z_{\alpha,\mathrm{reg}}),
$$
where $\mathcal{H}^{2d-2}$ denotes Hausdorff measure with the standard Euclidean normalization.
For $d\geq2$, the singular locus of each $Z_\alpha$ has complex dimension
at most $d-2$ and hence has zero $\mathcal{H}^{2d-2}$-measure
\cite[Chapter II, Proposition (5.6)]{Demailly}.
When $d=1$, $\mathcal{H}^0$ is counting measure, so $$\mu_F=\sum_\ell m_\ell\delta_{a_\ell},$$ where the $a_\ell$ are the distinct zeros of $F$ and $m_\ell$ are their multiplicities.
\end{enumerate}
\end{definition}

The following example illustrates the role of multiplicity
in these definitions.

\begin{example}\label{ex2.3}
Let $F(z)=(z_1-a_1)^m$, where $a_1\in\mathbb{C}$, $|a_1|<8$,
and $m$ is a positive integer. The zero set is
$\Pi:=\{z\in\mathbb{B}_8:z_1=a_1\}$,
and $F$ vanishes to order $m$ on $\Pi$. Thus
$$
\mathcal{Z}_F=\Pi,\qquad Z_F=m\Pi,\qquad [Z_F]=m[\Pi].
$$
For every test form $\eta$ as above and every Borel set
$U\subset\mathbb{B}_8$, we have
$$
\langle[Z_F],\eta\rangle=m\int_\Pi\eta,\qquad
\mu_F(U)=m\mathcal{H}^{2d-2}(U\cap\Pi).
$$
\end{example}

For $u\in C^2(\mathbb{B}_8)$, we use
$$
\begin{aligned}
	\partial u&=\frac{1}{2}\sum_{j=1}^{d}
	\left(\frac{\partial u}{\partial x_j}-i\frac{\partial u}{\partial y_j}\right)\mathrm{d}z_j,
	&\bar\partial u&=\frac{1}{2}\sum_{j=1}^{d}
	\left(\frac{\partial u}{\partial x_j}+i\frac{\partial u}{\partial y_j}\right)\mathrm{d}\bar z_j .
\end{aligned}
$$
Following \cite[Chapter III, Section 3]{Demailly}, we write
$$
\mathrm{d}=\partial+\bar\partial,\qquad
\mathrm{d}^c=\frac{i}{2\pi}(\bar\partial-\partial).
$$
Hence
$$
\mathrm{d}\mathrm{d}^c u
=\frac{i}{\pi}\partial\bar\partial u
=\frac{i}{\pi}\sum_{j,k=1}^d
\frac{\partial^2 u}{\partial z_j\partial\bar z_k}
\mathrm{d}z_j\wedge\mathrm{d}\bar z_k .
$$
The Lelong-Poincar\'e equation \cite[Chapter III, (2.15)]{Demailly} gives
\begin{equation}\label{eq2.7}
T_F:=\mathrm{d}\mathrm{d}^c\log|F|=[Z_F].
\end{equation}
We take the Euclidean trace of \eqref{eq2.7} by wedging both sides
with $\frac{\omega_E^{d-1}}{(d-1)!}$, where $\omega_E$ is the Euclidean
K\"ahler form
$$
\omega_E=\frac{i}{2}\sum_{j=1}^d
\mathrm{d}z_j\wedge\mathrm{d}\bar z_j
=\sum_{j=1}^d\mathrm{d}x_j\wedge\mathrm{d}y_j.
$$
The restriction of $\frac{\omega_E^{d-1}}{(d-1)!}$ to each
$Z_{\alpha,\mathrm{reg}}$ is the induced Euclidean volume form.
Thus the Euclidean trace of $[Z_F]$ is the measure $\mu_F$
defined in Definition \ref{de2.2}
\cite[Chapter III, (1.24) and Section 6.10]{Demailly},
\begin{equation}\label{eq2.8}
	[Z_F]\wedge\frac{\omega_E^{d-1}}{(d-1)!}=\mu_F.
\end{equation}

Writing $\mathrm{d}V=\frac{\omega_E^d}{d!}$, we have for every $u\in C^2(\mathbb{B}_8)$
$$
\mathrm{d}\mathrm{d}^c u\wedge\frac{\omega_E^{d-1}}{(d-1)!}
=\frac{1}{2\pi}\Delta u\mathrm{d}V.
$$
Applying this identity to $u=\log|F|$ in the sense of distributions
and combining \eqref{eq2.6}, \eqref{eq2.7} and \eqref{eq2.8}, we obtain
\begin{equation}\label{eq2.9}
  \mu=-\Delta v=\Delta\log|F|=2\pi\mu_F.
\end{equation}

\begin{lemma}[{\cite[Chapter III, (5.7)--(5.8) and Section 6.10]{Demailly}}]\label{le2.4}
For $x\in\mathbb{B}_8$ and $0<r<8-|x|$, define the divisor
density at scale $r$ by
\begin{equation}\label{eq2.10}
\nu_x(r):=\frac{\mu_F(\mathbb{B}_r(x))}{r^{2d-2}}.
\end{equation}
Then $r\mapsto\nu_x(r)$ is nondecreasing. There exists a constant $c_d>0$,
depending only on $d$, such that at every zero $x$ of $F$,
\begin{equation}\label{eq2.11}
  \mu_F(\mathbb{B}_r(x))\geq c_d r^{2d-2}
  \qquad 0<r<8-|x|.
\end{equation}
When $d=1$, $\nu_x(r)$ counts the zeros of $F$ in $\mathbb{B}_r(x)$
with multiplicity, and one may take $c_1=1$ in \eqref{eq2.11}.
\end{lemma}

\subsection{Divisor density and fixed-scale coverings}

In this subsection, we first control $\mu_F(U_{4r_*}(K))$
by the Bernstein index $N$ and obtain a local potential
estimate for $v$. We then derive a density estimate at points
of $S_a(F)$. Finally, we establish fixed-scale covering
estimates for sets where the divisor density is large.

\begin{lemma}\label{le2.5}
	There is a constant $C_d>0$ such that
	\begin{equation}
		\label{eq2.12}
		\mu_F(U_{4r_*}(K))\leq C_dN.
	\end{equation}
Moreover, for every $x\in K$,
	\begin{equation}
		\label{eq2.13}
	v(x)
		\leq
		C_dN+
		C_d
		\begin{cases}
		\displaystyle\int_{\mathbb{B}_{r_*}(x)}
		|x-\zeta|^{2-2d}\mathrm{d}\mu_F(\zeta),
		&d\geq2,\\
		\displaystyle\int_{\mathbb{B}_{r_*}(x)}
		\log\frac{r_*}{|x-\zeta|}\mathrm{d}\mu_F(\zeta),
		&d=1.
		\end{cases}
	\end{equation}
\end{lemma}

\begin{proof}
	Choose $x_0\in\overline{B_1}$ such that
	$$
	|F(x_0)|=\sup_{B_1}|F|>0,
	\qquad
	v(x_0)=N-1.
	$$

	Let $V=\mathbb{B}_3(x_0)$. Since $|x_0|\leq1$, we have
	$\mathbb{B}_4(x_0)\subset\subset\mathbb{B}_8$. With our normalization,
	the Jensen-Lelong formula applied to $\log|F|$ (see
	\cite[Chapter III, (6.9a)--(6.9b)]{Demailly}) gives
	\begin{equation}\label{eq2.14}
	\begin{aligned}
		\int_0^4
		\frac{\mu_F(\mathbb{B}_t(x_0))}{t^{2d-1}}\mathrm{d}t&=
		\frac{\pi^{d-1}}{(d-1)!}
		\left(
		\frac{1}{|\partial\mathbb{B}_4(x_0)|}
		\int_{\partial\mathbb{B}_4(x_0)}
		\log|F(\zeta)|\mathrm{d}S(\zeta)
		-\log|F(x_0)|
		\right)\\
		&\leq
		\frac{\pi^{d-1}}{(d-1)!}
		\left(
		\log\sup_{\mathbb{B}_4(x_0)}|F|
		-\log|F(x_0)|
		\right).
	\end{aligned}
	\end{equation}
	Combining \eqref{eq2.14} with
	$\mu_F(\mathbb{B}_t(x_0))\geq\mu_F(V)$ for $3\leq t\leq4$ gives
	$$
	\mu_F(V)\int_3^4 t^{1-2d}\mathrm{d}t
	\leq
	\int_0^4
	\frac{\mu_F(\mathbb{B}_t(x_0))}{t^{2d-1}}\mathrm{d}t
	\leq
	C_d\left(
	\log\sup_{\mathbb{B}_4(x_0)}|F|
	-\log|F(x_0)|
	\right).
	$$
	Hence
	\begin{equation}
		\label{eq2.15}
		\mu_F(V)
		\leq
		C_d\left(
		\log\sup_{\mathbb{B}_4(x_0)}|F|
		-\log|F(x_0)|
		\right)
		\leq C_dN.
	\end{equation}
	Since
	$
	U_{4r_*}(K)
	\subset V,
	$
	this proves \eqref{eq2.12}.

	Since $V=\mathbb{B}_3(x_0)\subset\subset\mathbb{B}_8$,
	\eqref{eq2.5} and \eqref{eq2.9} give
	\begin{equation}
		\label{eq2.16}
		v(z)
		=
		H_V(z)+2\pi\int_VG_V(z,\zeta)\mathrm{d}\mu_F(\zeta),
		\qquad z\in V,
	\end{equation}
	where $H_V\geq0$ is harmonic on $V$.
	Since the Green potential is nonnegative, evaluating
	\eqref{eq2.16} at $x_0$ yields
	\begin{equation}\label{eq2.17}
	0\leq H_V(x_0)\leq v(x_0)=N-1.
	\end{equation}
Since $K\subset\overline{\mathbb{B}_{\frac{3}{2}}(x_0)}$,
Harnack's inequality and \eqref{eq2.17} give
\begin{equation}\label{eq2.18}
	H_V(x)\leq C_d H_V(x_0)\leq C_d N,\qquad x\in K.
\end{equation}

	Since $\mathbb{B}_{r_*}(x)\subset V$ for every $x\in K$,
	we split the Green potential as follows:
	\begin{equation}\label{eq2.19}
			\int_VG_V(x,\zeta)\mathrm{d}\mu_F(\zeta)
		=
		\int_{V\setminus\mathbb{B}_{r_*}(x)}
		G_V(x,\zeta)\mathrm{d}\mu_F(\zeta)+
		\int_{\mathbb{B}_{r_*}(x)}
		G_V(x,\zeta)\mathrm{d}\mu_F(\zeta).
	\end{equation}
    
\smallskip
\noindent\textbf{Case 1: $d\geq2$.}
First, fix $x\in K$ with $F(x)\neq0$.
By the explicit formula for the Green kernel of a ball
\cite[Chapter I, Section 4.A, (4.2)]{Demailly}, we have
	\begin{equation}\label{eq2.20}
	0\leq G_V(x,\zeta)
	\leq C_d|x-\zeta|^{2-2d},
	\qquad \zeta\in V,\quad \zeta\neq x.
	\end{equation}

	On $V\setminus\mathbb{B}_{r_*}(x)$, we have $|x-\zeta|\geq r_*$.
	It follows from \eqref{eq2.20} and
	\eqref{eq2.15} that
	\begin{equation}\label{eq2.21}
	\begin{aligned}
		\int_{V\setminus\mathbb{B}_{r_*}(x)}
		G_V(x,\zeta)\mathrm{d}\mu_F(\zeta)
		&\leq
		C_dr_*^{2-2d}\mu_F(V)\\
		&\leq C_dN.
	\end{aligned}
	\end{equation}
	The same kernel bound \eqref{eq2.20} gives
	\begin{equation}\label{eq2.22}
	\int_{\mathbb{B}_{r_*}(x)}
	G_V(x,\zeta)\mathrm{d}\mu_F(\zeta)
	\leq
	C_d\int_{\mathbb{B}_{r_*}(x)}
	|x-\zeta|^{2-2d}\mathrm{d}\mu_F(\zeta).
	\end{equation}
	Combining \eqref{eq2.16} with
	\eqref{eq2.18}--\eqref{eq2.22},
	we obtain
	$$
	v(x)
	\leq
	C_dN+
	C_d\int_{\mathbb{B}_{r_*}(x)}
	|x-\zeta|^{2-2d}\mathrm{d}\mu_F(\zeta).
	$$
	This proves \eqref{eq2.13} when $F(x)\neq0$.
	
	Next, let $x\in K$ satisfy $F(x)=0$. Then
	\eqref{eq2.11} gives
	$$
	\mu_F(\mathbb{B}_t(x))\geq c_dt^{2d-2},
	\qquad 0<t<r_*.
	$$
	By Tonelli's theorem,
	$$
\begin{aligned}
		\int_{\mathbb{B}_{r_*}(x)}
		|x-\zeta|^{2-2d}\mathrm{d}\mu_F(\zeta)
		&\geq
		(2d-2)\int_0^{r_*}
		\frac{\mu_F(\mathbb{B}_t(x))}{t^{2d-1}}\mathrm{d}t\\
		&\geq
		(2d-2)c_d\int_0^{r_*}\frac{\mathrm{d}t}{t}
		=+\infty.
	\end{aligned}
$$
	Thus \eqref{eq2.13} also holds when $F(x)=0$. 
    
\smallskip
\noindent\textbf{Case 2: $d=1$.}
First, fix $x\in K$ with $F(x)\neq0$.
The logarithmic Green kernel of $V=\mathbb{B}_3(x_0)$ satisfies
\cite[Chapter I, Section 4.A, (4.2)]{Demailly}
$$
0\leq G_V(x,\zeta)
\leq\frac{1}{2\pi}\log\frac{6}{|x-\zeta|},
\qquad \zeta\in V\setminus\{x\}.
$$
Using \eqref{eq2.19}, we obtain
$$
\begin{aligned}
\int_VG_V(x,\zeta)\mathrm{d}\mu_F(\zeta)
&\leq\frac{\log\frac{6}{r_*}}{2\pi}\mu_F(V)
+\frac{1}{2\pi}\int_{\mathbb{B}_{r_*}(x)}
\log\frac{r_*}{|x-\zeta|}\mathrm{d}\mu_F(\zeta)\\
&\leq CN+C\int_{\mathbb {B}_{r_*}(x)}
\log\frac{r_*}{|x-\zeta|}\mathrm{d}\mu_F(\zeta),
\end{aligned}
$$
where the last inequality follows from \eqref{eq2.15} and the fact
that $r_*$ is fixed.
Combining this estimate with \eqref{eq2.16} and \eqref{eq2.18}
gives \eqref{eq2.13}.

Next, let $x\in K$ satisfy $F(x)=0$.
By \eqref{eq2.11},
$$
\mu_F(\mathbb{B}_r(x))\geq c_1,
\qquad 0<r<r_*.
$$
Hence, by Tonelli's theorem,
$$
\begin{aligned}
\int_{\mathbb{B}_{r_*}(x)}
\log\frac{r_*}{|x-\zeta|}\mathrm{d}\mu_F(\zeta)
&=\int_0^{r_*}\mu_F(\mathbb{B}_r(x))\frac{\mathrm{d}r}{r}\\
&\geq c_1\int_0^{r_*}\frac{\mathrm{d}r}{r}=+\infty.
\end{aligned}
$$
Thus \eqref{eq2.13} also holds at zeros of $F$.
This completes the proof.
\end{proof}

For each $x\in K$, we have $\mathbb{B}_{r_*}(x)\subset U_{4r_*}(K)$. Thus, by Lemma \ref{le2.4} and \eqref{eq2.12}, for $0<r\leq r_*$ we have
\begin{equation}\label{eq2.23}
    0\leq \nu_x(r)\leq \nu_x(r_*)
    \leq r_*^{2-2d}\mu_F(U_{4r_*}(K))
    \leq C_dN.
\end{equation}
We next use \eqref{eq2.13} to derive the following density
estimate for $x\in S_a(F)$.

\begin{lemma}
	\label{le2.6}
	There are constants $c_0>0$, $A_0\geq1$, and $c>0$,
	depending only on $d$, such that for all $a\geq A_0N$
	and $x\in S_a(F)$,
	\begin{equation}
		\label{eq2.24}
		\int_{\{0<r<r_*:\nu_x(r)\geq c_0\}}
		\nu_x(r)\frac{\mathrm{d}r}{r}
		\geq ca.
	\end{equation}
\end{lemma}

\begin{proof}
Set $c_0=2^{-(2d-2)}c_d$, where $c_d$ is the constant in
\eqref{eq2.11}.
Fix $a\geq0$ and $x\in S_a(F)$.
If $F(x)=0$, Lemma \ref{le2.4} gives
$\nu_x(r)\geq c_d\geq c_0$ for every $0<r<r_*$. Hence
$$
\int_{\{0<r<r_*:\nu_x(r)\geq c_0\}}
\nu_x(r)\frac{\mathrm{d}r}{r}
\geq c_d\int_0^{r_*}\frac{\mathrm{d}r}{r}
=+\infty.
$$
This proves \eqref{eq2.24} when $F(x)=0$.
We may therefore assume that $F(x)\neq0$.

For $d\geq2$ and $0<s<r_*$, we have
	$$
	s^{2-2d}
	=
	r_*^{2-2d}
	+
	(2d-2)\int_s^{r_*}r^{1-2d}\mathrm{d}r.
	$$
	Substituting $s=|x-\zeta|$ and applying Tonelli's theorem gives
	\begin{equation}\label{eq2.25}
		\begin{aligned}
			\int_{\mathbb{B}_{r_*}(x)}
			|x-\zeta|^{2-2d}\mathrm{d}\mu_F(\zeta)
			&=
			r_*^{2-2d}\mu_F(\mathbb{B}_{r_*}(x))+
			(2d-2)\int_0^{r_*}
			\frac{\mu_F(\mathbb{B}_r(x))}{r^{2d-1}}\mathrm{d}r\\
			&=
			\nu_x(r_*)+
			(2d-2)\int_0^{r_*}
			\nu_x(r)\frac{\mathrm{d}r}{r}.
		\end{aligned}
	\end{equation}
Using \eqref{eq2.23}, we obtain
\begin{equation}\label{eq2.26}
\int_{\mathbb{B}_{r_*}(x)}
|x-\zeta|^{2-2d}\mathrm{d}\mu_F(\zeta)
\leq C_dN+(2d-2)\int_0^{r_*}
\nu_x(r)\frac{\mathrm{d}r}{r}.
\end{equation}

For $d=1$, Tonelli's theorem yields
\begin{equation}\label{eq2.27}
\begin{aligned}
\int_{\mathbb{B}_{r_*}(x)}
\log\frac{r_*}{|x-\zeta|}\mathrm{d}\mu_F(\zeta)
&=\int_0^{r_*}\frac{\mu_F(\mathbb{B}_r(x))}{r}\mathrm{d}r\\
&=\int_0^{r_*}\nu_x(r)\frac{\mathrm{d}r}{r}.
\end{aligned}
\end{equation}

Since $x\in S_a(F)$ and $N\geq1$, we have $a\leq a+N-1\leq v(x)$.
Combining \eqref{eq2.13} with \eqref{eq2.26} for $d\geq2$
and with \eqref{eq2.27} for $d=1$, we obtain
	\begin{equation}\label{eq2.28}
		a
		\leq
		A_dN+
		B_d\int_0^{r_*}
		\nu_x(r)\frac{\mathrm{d}r}{r},
	\end{equation}
	where $A_d,B_d>0$ depend only on $d$. We split the integral in \eqref{eq2.28} as
	$$
	\int_0^{r_*}\nu_x(r)\frac{\mathrm{d}r}{r}=I(x)+J(x),
	$$
	where
	$$
	I(x):=\int_{\{0<r<r_*:\nu_x(r)<c_0\}}\nu_x(r)\frac{\mathrm{d}r}{r},
	\qquad
	J(x):=\int_{\{0<r<r_*:\nu_x(r)\geq c_0\}}\nu_x(r)\frac{\mathrm{d}r}{r}.
	$$

	To estimate $I(x)$, let $\delta_x=\operatorname{dist}(x,\mathcal{Z}_F)$,
	with $\delta_x=+\infty$ if $\mathcal{Z}_F=\varnothing$.
	Since $F(x)\neq0$, we have $\delta_x>0$. We consider two cases.
	
	\smallskip
\noindent\textbf{Case 1: \ $\delta_x\geq r_*$.} For every $0<r<r_*$, 	$\mathbb{B}_r(x)\cap\mathcal{Z}_F=\varnothing$. 	Hence $\nu_x(r)=0$ for $0<r<r_*$, and $I(x)=0$. 
		
\smallskip
\noindent\textbf{Case 2: $0<\delta_x<r_*$.} For $0<r\leq\delta_x$, $\mathbb{B}_r(x)\cap\mathcal{Z}_F=\varnothing$,  so $\nu_x(r)=0$. 	For $2\delta_x<r<r_*$, we can choose $z\in\mathcal{Z}_F$
		with $|z-x|<\frac{r}{2}$. Hence
		\begin{equation}\label{eq2.29}
			\overline{\mathbb{B}_{\frac{r}{2}}(z)}
			\subset
			\mathbb{B}_r(x)
			\subset\subset\mathbb{B}_8.
		\end{equation}
		Applying \eqref{eq2.11} at the zero $z$, we obtain
		$$
		\nu_x(r)
		\geq \frac{\mu_F(\mathbb{B}_{\frac{r}{2}}(z))}{r^{2d-2}}
		\geq \frac{c_d\left(\frac{r}{2}\right)^{2d-2}}{r^{2d-2}}
		=c_0.
		$$
	Hence
	$$
	\{0<r<r_*:0<\nu_x(r)<c_0\}
	\subset
	[\delta_x,2\delta_x]\cap(0,r_*).
	$$
	It follows that
	$$
		I(x)=\int_{\{0<r<r_*:0<\nu_x(r)<c_0\}}
		\nu_x(r)\frac{\mathrm{d}r}{r}\leq
		c_0\int_{\delta_x}^{\min\{2\delta_x,r_*\}}
		\frac{\mathrm{d}r}{r}\leq c_0\log2.
	$$
	
Thus, in both cases
\begin{equation}\label{eq2.30}
I(x)\leq c_0\log 2.
\end{equation}
	Substituting \eqref{eq2.30}
	into \eqref{eq2.28}, we obtain
	\begin{equation}\label{eq2.31}
	\begin{aligned}
		a
		&\leq
		A_dN+B_d\left(I(x)+J(x)\right)\\
		&\leq
		\left(A_d+B_dc_0\log2\right)N+B_dJ(x),
	\end{aligned}
	\end{equation}
	where we used $N\geq1$ in the last inequality. Choose $A_0=\max\{1,2(A_d+B_dc_0\log 2)\}$.
	For $a\geq A_0N$, \eqref{eq2.31} gives $J(x)\geq \frac{a}{2B_d}$,
	which proves \eqref{eq2.24} with $c=\frac{1}{2B_d}$.
\end{proof}

We now fix $0<r\leq r_*$ and estimate the number of balls needed
to cover the set of centers $x\in K$ for which $\nu_x(r)$ is large.

\begin{proposition}
	\label{pr2.7}
	There is a constant $C_d>0$ with the following property.
	For $k>0$ and $0<r\leq r_*$, set
	$$
	E(k,r):=\{x\in K:\nu_x(r)\geq k\}.
	$$
	There exist an integer $L\geq0$ and points $x_1,\ldots,x_L\in E(k,r)$
	such that
	\begin{equation}\label{eq2.32}
		E(k,r)\subset\bigcup_{\ell=1}^{L}B_{4r}(x_\ell),
		\qquad
		Lkr^{d-1}\leq C_dN.
	\end{equation}
	Furthermore, for each $\beta>0$,
	\begin{equation}
		\label{eq2.33}
		\mathcal{C}_{h_\beta}(E(k,r))
		\leq
		C_{d,\beta}\frac{N}{k}
		\left(\log\frac{1}{8r}\right)^{-\beta}.
	\end{equation}
\end{proposition}

\begin{proof}
	If $E(k,r)=\varnothing$, the conclusions hold with $L=0$.
	Otherwise, choose a maximal $4r$-separated family
	$$
	\{x_\ell\}_{\ell=1}^{L}\subset E(k,r),
	\qquad
	|x_\ell-x_j|\geq4r
	\:\:\text{for}\:\:\ell\neq j.
	$$
	The family is finite since $K$ is bounded and the points
	are $4r$-separated.
	By maximality,
	$$
	E(k,r)\subset\bigcup_{\ell=1}^{L}B_{4r}(x_\ell).
	$$

	The complex balls $\mathbb{B}_r(x_\ell)$ are pairwise
	disjoint and contained in $U_r(K)$. By the definitions of $E(k,r)$ and $\nu_x(r)$, we have
	$$
	\mu_F(\mathbb{B}_r(x_\ell))
	=
	r^{2d-2}\nu_{x_\ell}(r)
	\geq kr^{2d-2},
	\qquad 1\leq\ell\leq L.
	$$
	Consequently,
	\begin{equation}
		\label{eq2.34}
		Lkr^{2d-2}
		\leq
		\sum_{\ell=1}^{L}
		\mu_F(\mathbb{B}_r(x_\ell))=
		\mu_F\left(
		\bigcup_{\ell=1}^{L}\mathbb{B}_r(x_\ell)
		\right)
		\leq \mu_F(U_r(K)).
	\end{equation}

The set $K$ is a compact convex subset of $\mathbb{R}^d$, and
	$U_{4r_*}(K)\subset\subset\mathbb{B}_8$.
For $d\geq2$, applying~\cite[Theorem 2.1]{Berndtsson} to
the positive closed current $T_F$ of bidimension $(d-1,d-1)$
shows that
$$
t\longmapsto \frac{\mu_F(U_t(K))}{t^{d-1}}
$$
is nondecreasing for $0<t\leq4r_*$. For $d=1$, the same
monotonicity follows directly from $U_s(K)\subset U_t(K)$ for $0<s<t\leq4r_*$.
Thus, by \eqref{eq2.12}, we obtain
	\begin{equation}
		\label{eq2.35}
		\mu_F(U_r(K))
		\leq
		\left(\frac{r}{4r_*}\right)^{d-1}
		\mu_F(U_{4r_*}(K))
		\leq C_dNr^{d-1},
	\end{equation}
	where the fixed factor $(4r_*)^{1-d}$ is absorbed
	into $C_d$.
    
    Combining \eqref{eq2.34} and \eqref{eq2.35}
	and dividing by $r^{d-1}$, we obtain
	$$
	Lkr^{d-1}\leq C_dN.
	$$
This proves \eqref{eq2.32}.

	Finally, the covering balls $B_{4r}(x_\ell)$ have
	diameter $8r\leq8r_*=\frac{1}{8}<e^{-1}$.
	By \eqref{eq2.32} and the definitions of
	$\mathcal{C}_{h_\beta}$ and $h_\beta$, we obtain
	$$
	\mathcal{C}_{h_\beta}(E(k,r))
	\leq Lh_\beta(8r)\leq
	C_{d,\beta}\frac{N}{k}
	\left(\log\frac{1}{8r}\right)^{-\beta}.
	$$
	This proves \eqref{eq2.33}.
\end{proof}

\subsection{Proof of the Cartan-type estimate}

\begin{proof}[Proof of Theorem \ref{th2.1}]
	Fix $\beta>0$, and let $c_0,A_0,c$ be the constants
	in Lemma \ref{le2.6}.
	We first assume that $a\geq A_0N$.

	Choose $C_d'=\max\{1,c_0,C_d\}$, where $C_d$ is the constant
	in \eqref{eq2.23}.
	Set $M:=C_d'N$, so that
	$$
	0\leq\nu_x(r)\leq M,
	\qquad x\in K,\quad 0<r\leq r_*,
	$$
	and $M\geq c_0$ since $N\geq1$.
	Choose an integer $J\geq0$ such that
	\begin{equation}\label{eq2.36}
		k_j:=c_0 2^j \quad(0\leq j\leq J),
		\qquad k_J\leq M<2k_J.
	\end{equation}
	Then
	\begin{equation}
		\label{eq2.37}
		J+1\leq C_d\log(e+N).
	\end{equation}

	For $x\in K$, define
	$$
	L_j(x):=
	\int_0^{r_*}
	\mathbf{1}_{\{\nu_x(r)\geq k_j\}}\frac{\mathrm{d}r}{r},
	\qquad 0\leq j\leq J.
	$$
	Set $\eta:=\frac{c}{2}$.  By \eqref{eq2.36} and
	\eqref{eq2.24}, we obtain
	\begin{equation}
	\label{eq2.38}
	\sum_{j=0}^{J}k_jL_j(x)
	\geq
	\frac{1}{2}
	\int_{\{0<r<r_*:\nu_x(r)\geq c_0\}}
	\nu_x(r)\frac{\mathrm{d}r}{r}
	\geq \frac{ca}{2}=\eta a,
	\qquad x\in S_a(F).
\end{equation}

	Let $w_0,\ldots,w_J>0$ be independent of $x$ and satisfy
	$$
	\sum_{j=0}^{J}w_j=1.
	$$
	By \eqref{eq2.38}, for each $x\in S_a(F)$
	there exists $j=j(x)\in\{0,\ldots,J\}$ such that
	\begin{equation}
		\label{eq2.39}
		k_jL_j(x)\geq\eta aw_j .
	\end{equation}
	For each $0\leq j\leq J$, define the radius
	$$
	\rho_j:=r_*\exp\left(-\frac{\eta a w_j}{2k_j}\right)
	\in(0,r_*).
	$$
	These radii are independent of $x$.

	Fix $x\in S_a(F)$ and choose $j=j(x)$ as in
	\eqref{eq2.39}. If $\nu_x(\rho_j)<k_j$, then
	the monotonicity of $\nu_x$ gives $\nu_x(r)<k_j$ for all
	$0<r\leq\rho_j$. Hence, by \eqref{eq2.39}
	and the definition of $L_j(x)$,
	$$
	\eta a w_j
	\leq k_jL_j(x)
	\leq k_j\int_{\rho_j}^{r_*}\frac{\mathrm{d}r}{r}
	= k_j\log\frac{r_*}{\rho_j}
	= \frac{\eta a w_j}{2},
	$$
	a contradiction. Thus $\nu_x(\rho_j)\geq k_j$, so
	$x\in E(k_j,\rho_j)$. Since $x\in S_a(F)$ was arbitrary,
	\begin{equation}
		\label{eq2.40}
		S_a(F)\subset
		\bigcup_{j=0}^{J}E(k_j,\rho_j).
	\end{equation}

	By \eqref{eq2.33} in Proposition \ref{pr2.7},
	we have
	$$
	\mathcal{C}_{h_\beta}(E(k_j,\rho_j))
	\leq
	C_{d,\beta}\frac{N}{k_j}
	\left(\log\frac{1}{8\rho_j}\right)^{-\beta}.
	$$
    By the definition of $\rho_j$ and the choice $r_*=\frac{1}{64}$, we have
	$$
	\log\frac{1}{8\rho_j}
	=\log 8+\frac{\eta a w_j}{2k_j}
	\geq \frac{\eta a w_j}{2k_j}.
	$$
	It follows that
	$$
	\mathcal{C}_{h_\beta}(E(k_j,\rho_j))
	\leq
	C_{d,\beta}Na^{-\beta}
	k_j^{\beta-1}w_j^{-\beta}.
	$$
	Using \eqref{eq2.40} and the subadditivity of
	Hausdorff content, we obtain
	\begin{equation}
		\label{eq2.41}
		\mathcal{C}_{h_\beta}(S_a(F))
		\leq
		C_{d,\beta}Na^{-\beta}
		\sum_{j=0}^{J}
		k_j^{\beta-1}w_j^{-\beta}.
	\end{equation}

	Set
	$$
	q_\beta:=\frac{\beta-1}{\beta+1},
	\qquad
	W_\beta:=\sum_{\ell=0}^{J}k_\ell^{q_\beta},
	\qquad
	w_j:=\frac{k_j^{q_\beta}}{W_\beta}.
	$$
	Then we have
	\begin{equation}
		\label{eq2.42}
		\sum_{j=0}^{J}
		k_j^{\beta-1}w_j^{-\beta}
		=
		W_\beta^\beta
		\sum_{j=0}^{J}
		k_j^{\beta-1-\beta q_\beta}
		=
		W_\beta^{\beta+1}.
	\end{equation}
If $0<\beta<1$, then $q_\beta<0$, and
	$$
	W_\beta
	=
	c_0^{q_\beta}\sum_{j=0}^{J}2^{jq_\beta}
	\leq
	\frac{c_0^{q_\beta}}{1-2^{q_\beta}}
	\leq C_{d,\beta}.
	$$
	If $\beta=1$, then $q_1=0$, and \eqref{eq2.37} gives
	$$
	W_1=J+1\leq C_d\log(e+N).
	$$
	If $\beta>1$, then $q_\beta>0$, and
	$$
	W_\beta
	=
	k_J^{q_\beta}
	\sum_{\ell=0}^{J}2^{-\ell q_\beta}
	\leq
	\frac{k_J^{q_\beta}}{1-2^{-q_\beta}}
	\leq C_{d,\beta}N^{q_\beta}.
	$$
	Combining these estimates with
	\eqref{eq2.41} and
	\eqref{eq2.42}, and using
	$q_\beta(\beta+1)=\beta-1$, gives
	$$
	\mathcal{C}_{h_\beta}(S_a(F))
	\leq
	C_{d,\beta}
	\begin{cases}
		Na^{-\beta},
		& 0<\beta<1,\\[1mm]
		N[\log(e+N)]^2a^{-1},
		& \beta=1,\\[1mm]
		\left(\frac{N}{a}\right)^\beta,
		& \beta>1,
	\end{cases}
	$$
	for $a\geq A_0N$.

	The ball $B_{\frac{1}{2}}$ can be covered by at most $M_d$ balls of
	diameter $e^{-1}$. Since $h_\beta(e^{-1})=e^{1-d}$ and
	$S_a(F)\subset B_{\frac{1}{2}}$, we have
	$\mathcal{C}_{h_\beta}(S_a(F))\leq M_d e^{1-d}$ for all $a>0$.
	For $0<a<A_0N$, we obtain the desired estimate by increasing
	$C_{d,\beta}$. Together with the preceding estimate for
	$a\geq A_0N$, this proves \eqref{eq2.3}.

	Finally, let $E\subset B_{\frac{1}{2}}$ satisfy
	$
	\mathcal{C}_{h_\beta}(E)\geq m>0.
	$
	If $\sup_E|F|=0$, then $E\subset S_a(F)$ for every
	$a>0$.
	Letting $a\to+\infty$ in \eqref{eq2.3} gives
	$$
	0<m\leq \mathcal{C}_{h_\beta}(E)
	\leq \mathcal{C}_{h_\beta}(S_a(F))\to 0,
	$$
	a contradiction.
	Hence $\sup_E|F|>0$. Set
	$$
	a:=\log\frac{\sup_{B_1}|F|}{\sup_E|F|}\geq0.
	$$
	By \eqref{eq2.2}, $E\subset S_a(F)$.
	The case $a=0$ is immediate. If $a>0$, then
	$$
	m\leq \mathcal{C}_{h_\beta}(E)
	\leq \mathcal{C}_{h_\beta}(S_a(F)).
	$$
	Applying \eqref{eq2.3} and solving for
	$a$, we obtain
	$$
	\log\frac{\sup_{B_1}|F|}{\sup_E|F|}
	\leq
	C_{d,\beta}m^{-\frac{1}{\beta}}
	\begin{cases}
		N^{\frac{1}{\beta}},
		&0<\beta<1,\\[1mm]
		N[\log(e+N)]^2,
		&\beta=1,\\[1mm]
		N,
		&\beta>1.
	\end{cases}
	$$
	This completes the proof.
\end{proof}

\maketitle
\section{Spectral inequality}\label{sec3}

In this section, we establish a spectral inequality for $H_A$. The inequality holds for every $\beta>0$ and every compact observation set
$E\subset\Omega$ of positive $h_\beta$-Hausdorff content. We prove
it by applying the Remez-type inequality \eqref{eq2.4} to local
holomorphic extensions of spectral sums. The resulting $L^2(\Omega)$
estimate is used in Section \ref{sec4} to prove the
observability theorem.

\begin{theorem}
	\label{th3.1}
	 Let $d\geq1$ and $\beta,\rho>0$, and let $E\subset\Omega_\rho$ be a compact set
	with $m=\mathcal{C}_{h_\beta}(E)>0$. Then there exists a constant $C>0$,
	depending only on $d,\Omega,A,\rho,\beta$ and $m$, such that
	for every $\lambda\geq1$ and every $\varphi\in\operatorname{Ran}\Pi_\lambda$,
	\begin{equation}\label{eq3.1}
		\|\varphi\|_{L^\infty(\Omega)}
		\leq
		C\exp\left(C\Phi_\beta(\lambda)\right)
		\sup_{x\in E}|\varphi(x)|,
	\end{equation}
	where
	\begin{equation}\label{eq3.2}
		\Phi_\beta(\lambda)
		=
		\begin{cases}
			(1+\lambda)^{\frac{1}{2\beta}},
			&0<\beta<1,\\[1mm]
			(1+\lambda)^{\frac{1}{2}}[\log(e+\lambda)]^2,
			&\beta=1,\\[1mm]
			(1+\lambda)^{\frac{1}{2}},
			&\beta>1.
		\end{cases}
	\end{equation}
	In particular, after increasing $C$ if necessary, we have
	\begin{equation}\label{eq3.3}
		\|\varphi\|_{L^2(\Omega)}
		\leq
		C\exp\left( C\Phi_\beta(\lambda)\right)
		\sup_{x\in E}|\varphi(x)|.
	\end{equation}
\end{theorem}

The remainder of this section is devoted to the proof of
Theorem \ref{th3.1}.

\subsection{Elliptic lifting}

Fix $\lambda\geq1$ and let $\varphi\in\operatorname{Ran}\Pi_\lambda$. Write
\begin{equation}\label{eq3.4}
  \varphi=\sum_{\lambda_j\leq\lambda}c_j\varphi_j.
\end{equation}
Define
\begin{equation}
  \Psi(x,y)=\sum_{\lambda_j\leq\lambda}
       c_j e^{\sqrt{\lambda_j}y}\varphi_j(x),
  \qquad (x,y)\in\Omega\times\mathbb{R}.
  \label{eq3.5}
\end{equation}
It follows from \eqref{eq1.6} and \eqref{eq3.5} that
\begin{equation}\label{eq3.6}
  \operatorname{div}_x(A(x)\nabla_x\Psi)
       +\partial_y^2\Psi=0.
\end{equation}
Equivalently,
$$
  \operatorname{div}_{x,y}
      (\widetilde A(x)\nabla_{x,y}\Psi)=0,
  \qquad
  \widetilde A(x):=
  \begin{pmatrix}
  A(x)&0\\0&1
  \end{pmatrix}.
$$
The matrix $\widetilde A$ is uniformly elliptic and has real-analytic entries.
By the interior analytic regularity theorem of Morrey and Nirenberg \cite{MorreyNirenberg},
$\Psi$ is real analytic in $\Omega\times\mathbb{R}$, so
$\varphi=\Psi(\cdot,0)$ is real analytic in $\Omega$.

\begin{lemma}
	\label{le3.2}
	There exist constants $r'\in\left(0,\min\{1,R_A\}\right]$,
	$\theta\in\left(0,\frac{1}{16}\right)$, and $C\geq1$,
	depending only on $d,\kappa,M_A,R_A$, with the following property.
	Let $x_0\in\Omega$ and $0<r_0\leq r'$  satisfy $B_{4r_0}(x_0)\subset\subset\Omega$, and set
	$s_0=\theta r_0$.
	For every $\lambda\geq1$ and
	$\varphi\in\operatorname{Ran}\Pi_\lambda$, there exists
	a function $u$ holomorphic on a neighbourhood of
	$\overline{\mathbb{B}_8}$ such that
	$$
	u(x)=\varphi(x_0+s_0x),
	\qquad x\in B_8,
	$$
	and
	\begin{equation}
		\label{eq3.7}
		\sup_{\mathbb{B}_8}|u|
		\leq
		C r_0^{-\frac{d}{2}}e^{Cr_0\sqrt{\lambda}}
		\|\varphi\|_{L^2(\Omega)}.
	\end{equation}
\end{lemma}

\begin{proof}
	We divide the proof into three steps.

	\textit{Step 1. An $L^2$ bound for the lifted solution.}

	Set
	$
	Q_{2r_0}(x_0)
	=
	B_{2r_0}(x_0)\times(-2r_0,2r_0).
	$
	Since $B_{2r_0}(x_0)\subset\Omega$, orthonormality of the
	eigenfunctions in $L^2(\Omega)$ gives
	$$
\begin{aligned}
		\|\Psi\|_{L^2(Q_{2r_0}(x_0))}^2
		&\leq
		\|\Psi\|_{L^2(\Omega\times(-2r_0,2r_0))}^2
		\\
		&=
		\sum_{\lambda_j\leq\lambda}|c_j|^2
		\int_{-2r_0}^{2r_0}e^{2\sqrt{\lambda_j}y}\mathrm{d}y
		\\
		&\leq
		4r_0e^{4r_0\sqrt{\lambda}}
		\|\varphi\|_{L^2(\Omega)}^2.
	\end{aligned}
$$
	The last inequality uses
	$2\sqrt{\lambda_j}y\leq4r_0\sqrt{\lambda}$ for $|y|\leq2r_0$.
	Taking square roots, we obtain
	\begin{equation}
		\label{eq3.8}
		\|\Psi\|_{L^2(Q_{2r_0}(x_0))}
		\leq
		2r_0^{\frac{1}{2}}e^{2r_0\sqrt{\lambda}}
		\|\varphi\|_{L^2(\Omega)}.
	\end{equation}

	\textit{Step 2. Uniform derivative estimates for the spectral sum.}

	Define
	$$
	W(\xi,\tau)
	=
	\Psi(x_0+r_0\xi,r_0\tau),
	\qquad
	(\xi,\tau)\in Q_2:=B_2\times(-2,2).
	$$
	It satisfies
	$$
	\operatorname{div}_{\xi}
	\left(A(x_0+r_0\xi)\nabla_{\xi}W\right)
	+
	\partial_{\tau}^2W
	=
	0.
	$$
	The rescaled matrix $A(x_0+r_0\xi)$ satisfies the ellipticity bounds in
	\eqref{eq1.3} with the same constant $\kappa$.
	Since $r_0\leq r'\leq R_A$, the chain rule and \eqref{eq1.4}
	give, for every $\alpha\in\mathbb{N}_0^d$,
	$$
\begin{aligned}
		\left\|\partial_\xi^\alpha[A(x_0+r_0\xi)]\right\|_{L^\infty(B_2)}
		&= r_0^{|\alpha|}
		\|\partial_x^\alpha A\|_{L^\infty(B_{2r_0}(x_0))}\\
		&\leq M_A\left(\frac{r_0}{R_A}\right)^{|\alpha|}\alpha!
		\leq M_A\alpha!.
	\end{aligned}
$$
	
	Fix $R>0$ sufficiently small, depending only on $d,\kappa,M_A,R_A$,
	so that $B_R^{d+1}(0)\subset\subset Q_2$ and the interior analytic
	estimates below apply. The interior $H^2$ estimate
	\cite[Section 6.3.1, Theorem 1]{Evans} gives
	\begin{equation}\label{eq3.9}
		\|W\|_{H^2(B_R^{d+1}(0))}\leq C\|W\|_{L^2(Q_2)}.
	\end{equation}
	
	Applying the interior analytic estimates of Morrey and Nirenberg
	\cite[Section 5, (5.3)--(5.5)]{MorreyNirenberg} to the rescaled equation
	and using \eqref{eq3.9}, we obtain, for every integer $m\geq0$,
	\begin{equation}\label{eq3.10}
		\|\nabla^m W\|_{L^2(B_{\frac{R}{2}}^{d+1}(0))}
		\leq C H^m m!\|W\|_{H^2(B_R^{d+1}(0))}
		\leq C' H^m m!\|W\|_{L^2(Q_2)}.
	\end{equation}
Here $\nabla^m W$ denotes the tensor of all $m$th-order partial
derivatives of $W$ with respect to $(\xi,\tau)$. The constants
$C,C',H\geq1$ depend only on $d,\kappa,M_A,R_A$.

Fix an integer $s>\frac{d+1}{2}$ depending only on $d$.
For $\alpha\in\mathbb{N}_0^d$, let $m=|\alpha|$.
Applying the Sobolev embedding on
$B_{\frac{R}{2}}^{d+1}(0)$ to $\partial_\xi^\alpha W$
and then using \eqref{eq3.10} for derivative orders
$m,\ldots,m+s$, we obtain
$$
	\begin{aligned}
		|\partial_\xi^\alpha W(0,0)|
		&\leq C\sum_{j=0}^{s}
		\|\nabla^{m+j}W\|_{L^2(B_{\frac{R}{2}}^{d+1}(0))} \\
		&\leq C H^{m+s}(m+s)!\|W\|_{L^2(Q_2)}.
	\end{aligned}
	$$
	Since $(m+s)!\leq 2^{m+s}m!s!$ and $m!\leq d^m\alpha!$, where
	$\alpha!=\alpha_1!\cdots\alpha_d!$, it follows that
	\begin{equation}\label{eq3.11}
		|\partial_\xi^\alpha W(0,0)|
		\leq C_0 C_1^{|\alpha|}\alpha!\|W\|_{L^2(Q_2)},
		\qquad \alpha\in\mathbb{N}_0^d,
	\end{equation}
	where $C_0,C_1\geq1$ depend only on $d,\kappa,M_A,R_A$.
	
Since $\Psi(\cdot,0)=\varphi$, scaling gives	
	\begin{equation}\label{eq3.12}
		\partial_\xi^\alpha W(0,0)
		= r_0^{|\alpha|}\partial_x^\alpha\varphi(x_0),
		\qquad
		\|W\|_{L^2(Q_2)}
		= r_0^{-\frac{d+1}{2}}\|\Psi\|_{L^2(Q_{2r_0}(x_0))}.
	\end{equation}
	Substituting \eqref{eq3.12}
	into \eqref{eq3.11} and using \eqref{eq3.8}, we obtain
	\begin{equation}
		\label{eq3.13}
		\begin{aligned}
			|\partial_x^\alpha\varphi(x_0)|
			&\leq
			C_0C_1^{|\alpha|}\alpha!
			r_0^{-|\alpha|-\frac{d+1}{2}}
			\|\Psi\|_{L^2(Q_{2r_0}(x_0))}
			\\
			&\leq
			CC_1^{|\alpha|}\alpha!
			r_0^{-|\alpha|-\frac{d}{2}}
			e^{2r_0\sqrt{\lambda}}
			\|\varphi\|_{L^2(\Omega)}.
		\end{aligned}
	\end{equation}

	\textit{Step 3. Holomorphic extension.}

	Choose
$\theta=\frac{1}{64C_1}$, $s_0=\theta r_0,$
	and consider the Taylor series
	$$
	u(z)
	=
	\sum_{\alpha\in\mathbb{N}_0^d}
	\frac{\partial_x^\alpha\varphi(x_0)}{\alpha!}
	s_0^{|\alpha|}z^\alpha,
	\qquad z\in\mathbb{B}_{16}.
	$$
	Set
	$
	M_\lambda
	=
	C r_0^{-\frac{d}{2}}e^{2r_0\sqrt{\lambda}}
	\|\varphi\|_{L^2(\Omega)},
	$
	with $C$ as in \eqref{eq3.13}. Then
	$$
	\left|
	\frac{\partial_x^\alpha\varphi(x_0)}{\alpha!}
	s_0^{|\alpha|}z^\alpha
	\right|
	\leq
	M_\lambda
	(C_1\theta)^{|\alpha|}|z^\alpha|.
	$$

	For $|z|\leq16$, we have
	$|z^\alpha|\leq16^{|\alpha|}$. Hence
	\begin{equation}\label{eq3.14}
	\sum_{\alpha\in\mathbb{N}_0^d}
	\left|
	\frac{\partial_x^\alpha\varphi(x_0)}{\alpha!}
	s_0^{|\alpha|}z^\alpha
	\right|
	\leq
	M_\lambda
	\sum_{\alpha\in\mathbb{N}_0^d}
	(16C_1\theta)^{|\alpha|}
	=
	M_\lambda(1-16C_1\theta)^{-d}
	\leq
	2^dM_\lambda.
	\end{equation}
	By \eqref{eq3.14}, the Taylor series defining $u$
	converges absolutely and uniformly on $\overline{\mathbb{B}_{16}}$.
	Hence $u$ is holomorphic on $\mathbb{B}_{16}$.
	For $x\in\mathbb{R}^d$ near $0$, the Taylor expansion of $\varphi$
	at $x_0$ gives $u(x)=\varphi(x_0+s_0x)$.
Since $16s_0=\frac{r_0}{4C_1}\leq\frac{r_0}{4}$,
we have $B_{16s_0}(x_0)\subset\Omega$. By the identity theorem for real-analytic functions,
	$u(x)=\varphi(x_0+s_0x)$ for all $x\in B_{16}$.

	Since
	$
	\overline{\mathbb{B}_8}\subset\mathbb{B}_{16},
	$
	the function $u$ is holomorphic on a neighbourhood of
	$\overline{\mathbb{B}_8}$, and \eqref{eq3.14} gives
	$$
	\sup_{\mathbb{B}_8}|u|
	\leq
	2^dM_\lambda
	\leq
	C r_0^{-\frac{d}{2}}e^{Cr_0\sqrt{\lambda}}
	\|\varphi\|_{L^2(\Omega)}.
	$$
	This proves \eqref{eq3.7}.
\end{proof}

\subsection{A bound on the Bernstein index}
For every ball $B\subset\subset\Omega$, there exist constants $C_B,c_B>0$,
depending only on $d,\Omega,\kappa,M_A,R_A$ and $B$, such that
\begin{equation}\label{eq3.15}
  \|\varphi\|_{L^2(\Omega)}
  \leq C_B e^{c_B\sqrt{\lambda}}\|\varphi\|_{L^2(B)},
  \qquad \lambda\geq1,\quad \varphi\in\operatorname{Ran}\Pi_\lambda.
\end{equation}
This estimate follows from \cite[Theorem 1, (1.6)]{BurqMoyano}
by H\"older's inequality.
For the dependence of $C_B$ and $c_B$ on these parameters,
see \cite[(2.14)]{Nguyen2022}.

\begin{lemma}
	\label{le3.3}
	Let $\lambda\geq1$ and $0\neq\varphi\in\operatorname{Ran}\Pi_\lambda$.
	Take $x_0,r_0,s_0$ and the corresponding holomorphic extension $u$
	as in Lemma \ref{le3.2}.
	Then
	\begin{equation}
		N(u)
		=
		1+\log\frac{\sup_{\mathbb{B}_8}|u|}{\sup_{B_1}|u|}
		\leq C(1+\sqrt{\lambda}).
		\label{eq3.16}
	\end{equation}
The constant $C\geq1$ depends only on $d$, $\Omega$,
$\kappa$, $M_A$, $R_A$, and the ball
$B_{s_0}(x_0)$.
\end{lemma}

\begin{proof}
	Set $B:=B_{s_0}(x_0)$ and $M_B:=\sup_{B_1}|u|=\sup_B|\varphi|$.
	By \eqref{eq3.15},
	\begin{equation}\label{eq3.17}
		0<\|\varphi\|_{L^2(\Omega)}
		\leq
		C_Be^{c_B\sqrt{\lambda}}\|\varphi\|_{L^2(B)}
		\leq
		C_B|B|^{\frac{1}{2}}e^{c_B\sqrt{\lambda}}M_B.
	\end{equation}

	Combining \eqref{eq3.7} with
	\eqref{eq3.17}, we obtain
	$$
		\sup_{\mathbb{B}_8}|u|
		\leq
		C r_0^{-\frac{d}{2}}e^{Cr_0\sqrt{\lambda}}
		\|\varphi\|_{L^2(\Omega)}
	\leq
		Ce^{C\sqrt{\lambda}}M_B.
	$$
    Dividing by $M_B>0$, taking logarithms, and enlarging $C$
gives \eqref{eq3.16}.
\end{proof}

\subsection{Proof of the spectral inequality}

\begin{proof}[Proof of Theorem \ref{th3.1}]
	Fix $\beta,\rho>0$ and $\lambda\geq1$. Let $E\subset\Omega_\rho$
	be compact with $m:=\mathcal{C}_{h_\beta}(E)>0$.
	Let $\varphi\in\operatorname{Ran}\Pi_\lambda$.
	The estimate is immediate for $\varphi=0$. We therefore assume
	$\varphi\neq0$.

	Let $r'$ and $\theta$ be as in Lemma \ref{le3.2}.
	Choose $r_0=r_0(d,\kappa,M_A,R_A,\rho)$ such that
	$$
	0<r_0\leq\min\left\{r',\frac{\rho}{8}\right\}.
	$$
	Set $s_0:=\theta r_0$.
	By compactness of $\Omega_\rho$, we can choose
	$x_1,\ldots,x_L\in\Omega_\rho$ with
	$$
	\Omega_\rho
	\subset
\bigcup_{\ell=1}^L B_{\frac{s_0}{4}}(x_\ell).
	$$
	We fix such a covering depending only on $\Omega_\rho$ and $s_0$.
	Since
	$\operatorname{dist}(x_\ell,\partial\Omega)\geq\rho$
	and $4r_0\leq\frac{\rho}{2}$, we have
	$$
	B_{4r_0}(x_\ell)\subset\subset\Omega,
	\qquad 1\leq\ell\leq L.
	$$

	Since
	$$
	E=\bigcup_{\ell=1}^{L}
	\left(E\cap B_{\frac{s_0}{4}}(x_\ell)\right),
	$$
	the subadditivity of Hausdorff content gives
	$$
	m=\mathcal{C}_{h_\beta}(E)
	\leq \sum_{\ell=1}^{L}
	\mathcal{C}_{h_\beta}\left(E\cap B_{\frac{s_0}{4}}(x_\ell)\right).
	$$
Thus we may choose $i\in\{1,\ldots,L\}$ and set $x_0:=x_i$
such that $E_0:=E\cap B_{\frac{s_0}{4}}(x_0)$ satisfies
	$$
	\mathcal{C}_{h_\beta}(E_0)\geq\frac{m}{L}.
	$$
	Set
	$$
	E':=\frac{E_0-x_0}{s_0}
	\subset B_{\frac{1}{4}}\subset B_{\frac{1}{2}}.
	$$
	Since $E_0=x_0+s_0E'$ and $0<s_0<1$, \eqref{eq1.11} gives
	\begin{equation}\label{eq3.18}
		\mathcal{C}_{h_\beta}(E')
		\geq s_0^{1-d}\mathcal{C}_{h_\beta}(E_0)
		\geq s_0^{1-d}\frac{m}{L}=:m_0>0.
	\end{equation}

	Let $u$ be the holomorphic extension of $x\mapsto\varphi(x_0+s_0x)$
	provided by Lemma \ref{le3.2}.
	Since $x_0+s_0E'=E_0\subset E$, we have
	\begin{equation}\label{eq3.19}
		\sup_{E'}|u|=\sup_{E_0}|\varphi|\leq\sup_E|\varphi|.
	\end{equation}
	By Lemma \ref{le3.3},
	$$
	N(u)\leq C(1+\sqrt\lambda).
	$$

	We apply \eqref{eq2.4} with $F=u$ and $E=E'$,
	using \eqref{eq3.18} and \eqref{eq3.19}.
    In the following estimates, $C$ may change from line to line and may also depend on $\beta$ and $m_0$.
If $0<\beta<1$, this gives
	\begin{equation}
		\label{eq3.20}
		\begin{aligned}
			\sup_{B_1}|u|
			&\leq
			\exp\left(CN(u)^{\frac{1}{\beta}}\right)\sup_{E'}|u|\\
			&\leq
			\exp\left(C(1+\lambda)^{\frac{1}{2\beta}}\right)
			\sup_E|\varphi|.
		\end{aligned}
	\end{equation}
	For $\beta=1$, we use $\log(e+N(u))\leq C\log(e+\lambda)$ to obtain
	\begin{equation}\label{eq3.21}
		\sup_{B_1}|u|
		\leq
		\exp\!\left(
		C\sqrt{1+\lambda}[\log(e+\lambda)]^2
		\right)
		\sup_E|\varphi|.
	\end{equation}
	For $\beta>1$,
	\begin{equation}
		\label{eq3.22}
		\sup_{B_1}|u|
		\leq
		\exp(C\sqrt{1+\lambda})\sup_E|\varphi|.
	\end{equation}

	Set $B=B_{s_0}(x_0)$, so that $\sup_B|\varphi|=\sup_{B_1}|u|$.
	Applying \cite[Theorem 1, (1.6)]{BurqMoyano} with $E_1=B$ and
	$\Lambda=\sqrt{\lambda}$, we obtain
	\begin{equation}\label{eq3.23}
		\|\varphi\|_{L^\infty(\Omega)}
		\leq C_B e^{c_B\sqrt{\lambda}}\|\varphi\|_{L^1(B)}
		\leq C_B |B| e^{c_B\sqrt{\lambda}}\sup_{B_1}|u|.
	\end{equation}
Since $B$ is chosen from a fixed finite family, the constants
in \eqref{eq3.16} and \eqref{eq3.23} can be chosen independently
of the selected center $x_0$.

With $\Phi_\beta$ as in \eqref{eq3.2}, we combine
	\eqref{eq3.20}--\eqref{eq3.22}
	with \eqref{eq3.23} to obtain
	$$
\begin{aligned}
		\|\varphi\|_{L^\infty(\Omega)}
		&\leq
		Ce^{C\sqrt\lambda}\sup_{B_1}|u|\\
		&\leq
		C\exp\left(C\sqrt\lambda+C\Phi_\beta(\lambda)\right)
		\sup_E|\varphi|\\
		&\leq
		C\exp\left(C\Phi_\beta(\lambda)\right)
		\sup_E|\varphi|.
	\end{aligned}
$$
	The last inequality follows from $\sqrt{\lambda}\leq\Phi_\beta(\lambda)$.
	This proves \eqref{eq3.1}.
	Since $\Omega$ is bounded,
	$$
	\|\varphi\|_{L^2(\Omega)}\leq |\Omega|^{\frac{1}{2}}\|\varphi\|_{L^\infty(\Omega)}.
	$$
	Thus \eqref{eq3.3} follows from \eqref{eq3.1}.
\end{proof}

\maketitle

\section{Proof of the observability theorem}
\label{sec4}

We first use a Lebeau-Robbiano iteration \cite{LebeauRobbiano,Miller2010,DuyckaertsMiller}
to establish an abstract observability criterion. We then combine this
criterion with the spectral inequality \eqref{eq3.3}
to prove Theorem \ref{th1.1}.
For $0<T\leq1$, we also derive the upper bounds on $\log C_{obs}$
stated in Remark \ref{re1.3}.

\subsection{An abstract Lebeau-Robbiano criterion for observability}

Let $H$ be a nonnegative self-adjoint operator on
$L^2(\Omega)$, and set
$$
S(t)=e^{-tH},
\qquad
\Pi_\lambda=\mathbf{1}_{[0,\lambda]}(H),\quad \lambda\geq0.
$$
By the spectral theorem, we have
\begin{equation}\label{eq4.1}
\|S(t)g\|_{L^2(\Omega)}\leq\|g\|_{L^2(\Omega)},
\qquad
S(t)\Pi_\lambda=\Pi_\lambda S(t),
\end{equation}
for every $t\geq0$ and $g\in L^2(\Omega)$.
Fix $\lambda_0\geq1$ and a function
$\Phi:[\lambda_0,\infty)\to[0,\infty)$.
Let $Y$ be a Banach space and let $\mathcal{D}\subset L^2(\Omega)$
be a linear subspace such that
$$
\operatorname{Ran}\Pi_\lambda\subset\mathcal{D}
\quad\text{for every } \lambda\geq\lambda_0,
\qquad
\operatorname{Ran}S(t)\subset\mathcal{D}
\quad\text{for every } t>0.
$$
Let $\mathcal{B}:\mathcal{D}\to Y$ be a linear observation operator.

Suppose that there exist constants $C_0,C_1>0$ and $\sigma\geq0$
such that, for every $g\in L^2(\Omega)$,
\begin{equation}
	\label{eq4.2}
	\|\Pi_\lambda g\|_{L^2(\Omega)}
	\leq
	C_0e^{C_0\Phi(\lambda)}
	\|\mathcal{B}\Pi_\lambda g\|_Y,
	\qquad \lambda\geq\lambda_0,
\end{equation}
and
\begin{equation}
	\label{eq4.3}
	\|\mathcal{B}S(t)g\|_Y
	\leq
	C_1t^{-\sigma}\|g\|_{L^2(\Omega)},
	\qquad 0<t\leq1.
\end{equation}
The spectral theorem gives
\begin{equation}
	\label{eq4.4}
	\|(I-\Pi_\lambda)S(t)g\|_{L^2(\Omega)}
	\leq
	e^{-\lambda t}\|g\|_{L^2(\Omega)},
	\qquad t\geq0,\quad \lambda\geq\lambda_0.
\end{equation}

By \eqref{eq4.3}, $\mathcal{B}S(a):L^2(\Omega)\to Y$
is bounded for every $0<a\leq1$. Since
$\mathcal{B}S(t)g=(\mathcal{B}S(a))S(t-a)g$ for $t>a$,
the strong continuity of $S$ implies that
$t\mapsto\mathcal{B}S(t)g$ is continuous on $(0,\infty)$.

\begin{proposition}
	\label{pr4.1}
	Assume that \eqref{eq4.2} and \eqref{eq4.3} hold.
	Suppose that $\Phi$ is nondecreasing and satisfies
	\begin{equation}
		\label{eq4.5}
		\sum_{k=0}^{\infty}
		\frac{\Phi(q^{k+1}\lambda)}{q^k\lambda}<\infty
	\end{equation}
	for some $q>1$ and every $\lambda\geq\lambda_0$.
	Then, for every $T>0$, there exists a finite constant $C_T>0$
	such that
	\begin{equation}
		\label{eq4.6}
		\|S(T)g\|_{L^2(\Omega)}
		\leq
		C_T\int_0^T
		\|\mathcal{B}S(t)g\|_Y\mathrm{d}t,
		\qquad g\in L^2(\Omega).
	\end{equation}
\end{proposition}

\begin{proof}
	Choose $q>1$ so that \eqref{eq4.5} holds.
	For $\lambda\geq\lambda_0$, define
	\begin{equation}
		\label{eq4.7}
		\widehat\Phi(\lambda):=\Phi(\lambda)+\log(e+\lambda).
	\end{equation}
	Since $\Phi\leq\widehat\Phi$, we may replace $\Phi$ by $\widehat\Phi$
	in \eqref{eq4.2} without changing $C_0$.
	Moreover, we have
	$$
\begin{aligned}
		\sum_{k=0}^{\infty}
		\frac{\log(e+q^{k+1}\lambda)}{q^k\lambda}
		&\leq \frac{1}{\lambda}\sum_{k=0}^{\infty}
		\frac{\log(e+\lambda)+(k+1)\log q}{q^k}\\
		&\leq \frac{C_q}{\lambda}\left(1+\log(e+\lambda)\right),
	\end{aligned}
$$
	where $C_q$ depends only on $q$.
	Thus \eqref{eq4.5} also holds
	for $\widehat\Phi$.

	\textit{Step 1. A one-step estimate.}

Fix $g\in L^2(\Omega)$, $0<\tau\leq1$, and
$\lambda\geq\lambda_0$.
	For $t\in[\frac{\tau}{2},\tau]$, \eqref{eq4.1}
	and \eqref{eq4.2} give
	$$
\begin{aligned}
		\|S(\tau)\Pi_\lambda g\|_{L^2(\Omega)}
		&= \|S(\tau-t)S(t)\Pi_\lambda g\|_{L^2(\Omega)}\\
		&\leq \|S(t)\Pi_\lambda g\|_{L^2(\Omega)}\\
		&\leq C_0 e^{C_0\widehat\Phi(\lambda)}
		\|\mathcal{B}S(t)\Pi_\lambda g\|_Y.
	\end{aligned}
$$
	Averaging over $[\frac{\tau}{2},\tau]$ gives
	\begin{equation}
		\label{eq4.8}
		\|S(\tau)\Pi_\lambda g\|_{L^2(\Omega)}
		\leq
		\frac{2C_0}{\tau}
		e^{C_0\widehat\Phi(\lambda)}
		\int_{\frac{\tau}{2}}^{\tau}
		\|\mathcal{B}S(t)\Pi_\lambda g\|_Y\mathrm{d}t.
	\end{equation}
For $\frac{\tau}{2}\leq t\leq\tau$, we use
	$S(t)=S(\frac{t}{2})^2$ together with
	\eqref{eq4.3} and \eqref{eq4.4} to obtain
	\begin{equation}
		\label{eq4.9}
		\begin{aligned}
			\|\mathcal{B}S(t)(I-\Pi_\lambda)g\|_Y
			&\leq
			C_1\left(\frac{t}{2}\right)^{-\sigma}
			\left\|S\left(\frac{t}{2}\right)(I-\Pi_\lambda)g\right\|_{L^2(\Omega)}\\
			&\leq
			C_1\left(\frac{t}{2}\right)^{-\sigma}
			e^{-\frac{\lambda t}{2}}\|g\|_{L^2(\Omega)}\\
			&\leq
			C_1 4^\sigma\tau^{-\sigma}
			e^{-\frac{\lambda\tau}{4}}\|g\|_{L^2(\Omega)}.
		\end{aligned}
	\end{equation}

	Combining \eqref{eq4.8} and \eqref{eq4.9}
	with \eqref{eq4.4} at $t=\tau$, we obtain
	\begin{align}
		\|S(\tau)g\|_{L^2(\Omega)}
		&\leq \|S(\tau)\Pi_\lambda g\|_{L^2(\Omega)}
		+\|S(\tau)(I-\Pi_\lambda)g\|_{L^2(\Omega)}
		\notag\\
		&\leq \frac{2C_0}{\tau}e^{C_0\widehat\Phi(\lambda)}
		\int_{\frac{\tau}{2}}^\tau \|\mathcal{B} S(t)\Pi_\lambda g\|_Y\mathrm{d}t
		+ e^{-\lambda\tau}\|g\|_{L^2(\Omega)}
		\notag\\
		&\leq \frac{2C_0}{\tau}e^{C_0\widehat\Phi(\lambda)}
		\biggl(
		\int_{\frac{\tau}{2}}^\tau \|\mathcal{B} S(t)g\|_Y\mathrm{d}t
		+ \int_{\frac{\tau}{2}}^\tau \|\mathcal{B} S(t)(I-\Pi_\lambda)g\|_Y\mathrm{d}t
		\biggr)
		+ e^{-\lambda\tau}\|g\|_{L^2(\Omega)}
		\notag\\
		&\leq C_*\tau^{-1}e^{C_*\widehat\Phi(\lambda)}
		\int_0^\tau \|\mathcal{B} S(t)g\|_Y\mathrm{d}t
		+
		\left[
		C_*\tau^{-\sigma} e^{C_*\widehat\Phi(\lambda)-\frac{\lambda\tau}{4}}
		+ e^{-\lambda\tau}
		\right]\|g\|_{L^2(\Omega)},
		\label{eq4.10}
	\end{align}
	where $C_*=\max\{1,2C_0,4^\sigma C_0C_1\}$.

	\textit{Step 2. Choice of time steps and weights.}

	Choose
	$
	K>4(C_*+\sigma+1),
	$
	and define
	\begin{equation}
		\label{eq4.11}
		\tau(\lambda)
		:=
		K\frac{\widehat\Phi(q\lambda)}{\lambda},
		\qquad
		g_*(\lambda)
		:=
		C_*^{-1}\tau(\lambda)
		e^{-C_*\widehat\Phi(\lambda)}.
	\end{equation}

	For $\lambda\geq\lambda_0$, choose an integer $n\geq0$ such that
	$q^n\lambda_0\leq\lambda<q^{n+1}\lambda_0$.
	By the monotonicity of $\widehat\Phi$,
	$$
	0<\tau(\lambda)
	=K\frac{\widehat\Phi(q\lambda)}{\lambda}
	\leq Kq\frac{\widehat\Phi(q^{n+2}\lambda_0)}{q^{n+1}\lambda_0}
	\longrightarrow0
	\qquad\text{as }\lambda\to\infty,
	$$
	since $n\to\infty$ and $\widehat\Phi$ satisfies
	\eqref{eq4.5} at $\lambda_0$.
	Hence we may choose $\lambda_*\geq\lambda_0$ such that
	$0<\tau(\lambda)\leq1$ for every $\lambda\geq\lambda_*$.

	Since $\widehat\Phi(q\lambda)\leq\widehat\Phi(q^2\lambda)$
	and $K\widehat\Phi(q\lambda)\geq1$, \eqref{eq4.11} gives
	\begin{equation}
		\label{eq4.12}
		\frac{\tau(\lambda)}{\tau(q\lambda)}
		=
		q\frac{\widehat\Phi(q\lambda)}{\widehat\Phi(q^2\lambda)}
		\leq q,
		\qquad
		\tau(\lambda)\geq\lambda^{-1}.
	\end{equation}
	By \eqref{eq4.7} and \eqref{eq4.12}, we have
	\begin{equation}\label{eq4.13}
		\tau(\lambda)^{-\sigma}\leq\lambda^\sigma\leq e^{\sigma\widehat\Phi(q\lambda)}.
	\end{equation}
	Substituting \eqref{eq4.11} and using \eqref{eq4.12}
	and \eqref{eq4.13}, we obtain
	\begin{equation}\label{eq4.14}
		\begin{aligned}
			&\frac{g_*(\lambda)}{g_*(q\lambda)}
			\left[C_*\tau(\lambda)^{-\sigma}
			e^{C_*\widehat\Phi(\lambda)-\frac{\lambda\tau(\lambda)}{4}}
			+e^{-\lambda\tau(\lambda)}\right]\\
			&\quad = \frac{\tau(\lambda)}{\tau(q\lambda)}
			\left[C_*\tau(\lambda)^{-\sigma}
			e^{-(\frac{K}{4}-C_*)\widehat\Phi(q\lambda)}
			+e^{-(K-C_*)\widehat\Phi(q\lambda)-C_*\widehat\Phi(\lambda)}\right]\\
			&\quad \leq
			C_*q\exp\!\left[-\left(\frac{K}{4}-C_*-\sigma\right)
			\widehat\Phi(q\lambda)\right]
			+q e^{-(K-C_*)\widehat\Phi(q\lambda)}.
		\end{aligned}
	\end{equation}
	By the choice of $K$ and \eqref{eq4.7}, the right-hand side of
	\eqref{eq4.14} tends to zero as $\lambda\to\infty$.
	Hence, after increasing $\lambda_*$ if necessary, we obtain
	\begin{equation}
		\label{eq4.15}
		g_*(\lambda)
		\Big[
		C_*\tau(\lambda)^{-\sigma}
		e^{C_*\widehat\Phi(\lambda)
			-\frac{\lambda\tau(\lambda)}{4}}
		+
		e^{-\lambda\tau(\lambda)}
		\Big]
		\leq
		g_*(q\lambda),
	\end{equation}
	for all $\lambda\geq\lambda_*$.

	We take $\tau=\tau(\lambda)$ in
	\eqref{eq4.10} and use \eqref{eq4.11}
	and \eqref{eq4.15} to obtain
	\begin{equation}
		\label{eq4.16}
		g_*(\lambda)
		\|S(\tau(\lambda))g\|_{L^2(\Omega)}
		-
		g_*(q\lambda)\|g\|_{L^2(\Omega)}
		\leq
		\int_0^{\tau(\lambda)}
		\|\mathcal{B}S(t)g\|_Y\mathrm{d}t.
	\end{equation}

	\textit{Step 3. A telescoping argument.}

	For $\Lambda\geq\lambda_*$, set
	\begin{equation}
		\label{eq4.17}
		\Lambda_k:=q^k\Lambda,
		\qquad
		\tau_k:=\tau(\Lambda_k),
		\qquad
		T_k=T_k(\Lambda):=\sum_{j=k}^{\infty}\tau_j,\qquad k=0,1,2,\ldots.
	\end{equation}
	Since $\widehat\Phi$ satisfies \eqref{eq4.5},
	$\sum_{j=0}^{\infty}\tau_j$ converges, so $T_k\downarrow0$
	with $T_k-T_{k+1}=\tau_k$.

	For $\Lambda=q^m\lambda_*$, \eqref{eq4.11} and \eqref{eq4.17} give
	$$
	T_0(q^m\lambda_*)
	=
	K\sum_{j=m}^{\infty}
	\frac{\widehat\Phi(q^{j+1}\lambda_*)}{q^j\lambda_*}
	\longrightarrow0
	\quad\text{as }m\to\infty.
	$$
	Given $T>0$, choose $\Lambda\geq\lambda_*$
	such that $T_0(\Lambda)\leq T$.

	Let $f\in L^2(\Omega)$.
	Taking $\lambda=\Lambda_k$ and $g=S(T_{k+1})f$ in
	\eqref{eq4.16}, we obtain
	\begin{equation}\label{eq4.18}
		\begin{aligned}
			&g_*(\Lambda_k)\|S(\tau_k)S(T_{k+1})f\|_{L^2(\Omega)}
			-g_*(\Lambda_{k+1})\|S(T_{k+1})f\|_{L^2(\Omega)}\\
			&\quad= g_*(\Lambda_k)\|S(T_k)f\|_{L^2(\Omega)}
			-g_*(\Lambda_{k+1})\|S(T_{k+1})f\|_{L^2(\Omega)}\\
			&\quad\leq \int_0^{\tau_k}
			\|\mathcal{B} S(s)S(T_{k+1})f\|_Y\mathrm{d}s\\
			&\quad= \int_0^{\tau_k}
			\|\mathcal{B} S(T_{k+1}+s)f\|_Y\mathrm{d}s\\
			&\quad= \int_{T_{k+1}}^{T_k}
			\|\mathcal{B} S(t)f\|_Y\mathrm{d}t
			\qquad (t=T_{k+1}+s).
		\end{aligned}
	\end{equation}
	Summing \eqref{eq4.18} over $k=0,\ldots,n$ gives
	\begin{equation}\label{eq4.19}
	g_*(\Lambda)\|S(T_0)f\|_{L^2(\Omega)}
	-
	g_*(\Lambda_{n+1})\|S(T_{n+1})f\|_{L^2(\Omega)}
	\leq
	\int_{T_{n+1}}^{T_0}
	\|\mathcal{B}S(t)f\|_Y\mathrm{d}t.
	\end{equation}
By \eqref{eq4.1} and $\tau(\Lambda_{n+1})\leq1$, we have
	\begin{equation}\label{eq4.20}
	0
	\leq
	g_*(\Lambda_{n+1})
	\|S(T_{n+1})f\|_{L^2(\Omega)}
	\leq
	C_*^{-1}
	e^{-C_*\widehat\Phi(\Lambda_{n+1})}
	\|f\|_{L^2(\Omega)}
	\longrightarrow0\quad\text{as }n\to\infty.
	\end{equation}
    Since $T_{n+1}\downarrow0$, we may let $n\to\infty$ in \eqref{eq4.19}. Using \eqref{eq4.20} and the monotone convergence theorem, we obtain 
	$$
	g_*(\Lambda)\|S(T_0)f\|_{L^2(\Omega)}
	\leq
	\int_0^{T_0}
	\|\mathcal{B}S(t)f\|_Y\mathrm{d}t.
	$$

	Since $T_0\leq T$, \eqref{eq4.1} yields
	$$
	\|S(T)f\|_{L^2(\Omega)}
	\leq
	\|S(T_0)f\|_{L^2(\Omega)}
	\leq
	g_*(\Lambda)^{-1}
	\int_0^T
	\|\mathcal{B}S(t)f\|_Y\mathrm{d}t.
	$$
	This proves \eqref{eq4.6}.

	For any $\Lambda\geq\lambda_*$ with $T_0(\Lambda)\leq T$, we may take
	$C_T=g_*(\Lambda)^{-1}$. By \eqref{eq4.11} and
	\eqref{eq4.12}, we have
	\begin{equation}
		\label{eq4.21}
		\log C_T
		\leq C_*\widehat\Phi(\Lambda)+\log\Lambda+\log C_*.
	\end{equation}
\end{proof}

\subsection{Application to the heat equation}

\begin{proof}[Proof of Theorem \ref{th1.1}]
Let $\rho,\beta>0$ and let $E\subset\Omega_\rho$ be compact with
$\mathcal{C}_{h_\beta}(E)>0$.

We apply Proposition \ref{pr4.1} with
$$
H=H_A,\qquad
Y=C(E),\qquad
\mathcal{D}=L^2(\Omega)\cap C(\Omega),\qquad
\mathcal{B}v=v|_E\quad(v\in\mathcal{D}).
$$
By elliptic and parabolic interior regularity, respectively, we have
$$
\operatorname{Ran}\Pi_\lambda\subset\mathcal{D} \quad(\lambda\geq1),
\qquad
\operatorname{Ran}e^{-tH_A}\subset\mathcal{D} \quad(t>0).
$$

We first verify \eqref{eq4.3}. By the $L^\infty$-contractivity of $e^{-tH_A}$, the Gagliardo-Nirenberg inequality for its associated Dirichlet form, and \cite[Theorem 6.2]{Ouhabaz}, we obtain, for every
$f\in L^2(\Omega)$ and $0<t\leq1$,
\begin{equation}\label{eq4.22}
  \|e^{-tH_A}f\|_{L^\infty(\Omega)}
  \leq Ct^{-\frac{d}{4}}\|f\|_{L^2(\Omega)}.
\end{equation}
By \eqref{eq4.22}, we have
$$
\|\mathcal{B} e^{-tH_A}f\|_{C(E)}
=\sup_{x\in E}|(e^{-tH_A}f)(x)|
\leq \|e^{-tH_A}f\|_{L^\infty(\Omega)}
\leq Ct^{-\frac{d}{4}}\|f\|_{L^2(\Omega)}.
$$
Thus \eqref{eq4.3} holds with $\sigma=\frac{d}{4}$.

Applying \eqref{eq3.3} to $\varphi=\Pi_\lambda g$ gives
\eqref{eq4.2} with $\lambda_0=1$ and $\Phi=\Phi_\beta$.
By \eqref{eq3.2}, $\Phi_\beta$ is nondecreasing.
We now check the summability condition \eqref{eq4.5} for $\Phi_\beta$.

Fix $q>1$ and let $\lambda\geq1$.
For $0<\beta<1$, we apply \eqref{eq3.2} in two cases.

\begin{enumerate}
\item $0<\beta\leq\frac{1}{2}$.
Since $\frac{1}{2\beta}\geq1$, \eqref{eq3.2} gives
$$
\sum_{k=0}^{\infty}\frac{\Phi_\beta(q^{k+1}\lambda)}{q^k\lambda}
=\sum_{k=0}^{\infty}\frac{(1+q^{k+1}\lambda)^{\frac{1}{2\beta}}}{q^k\lambda}
\geq\sum_{k=0}^{\infty}q=+\infty.
$$
Thus, for $0<\beta\leq\frac{1}{2}$, condition \eqref{eq4.5} does not hold.

\item $\frac{1}{2}<\beta<1$.
By \eqref{eq3.2}, we have
\begin{equation}\label{eq4.23}
\begin{aligned}
\sum_{k=0}^{\infty}\frac{\Phi_\beta(q^{k+1}\lambda)}{q^k\lambda}
&=\sum_{k=0}^{\infty}
  \frac{(1+q^{k+1}\lambda)^{\frac{1}{2\beta}}}{q^k\lambda}\\
&\leq (q+1)^{\frac{1}{2\beta}}\lambda^{\frac{1}{2\beta}-1}
  \sum_{k=0}^{\infty}q^{k(\frac{1}{2\beta}-1)}\\
&=\frac{(q+1)^{\frac{1}{2\beta}}}{1-q^{\frac{1}{2\beta}-1}}
  \lambda^{\frac{1}{2\beta}-1}.
\end{aligned}
\end{equation}
\end{enumerate}

If $\beta=1$, then \eqref{eq3.2} gives
\begin{equation}\label{eq4.24}
\begin{aligned}
\sum_{k=0}^{\infty}\frac{\Phi_1(q^{k+1}\lambda)}{q^k\lambda}
&\leq \frac{C_q}{\sqrt{\lambda}}
\sum_{k=0}^{\infty}q^{-\frac{k}{2}}
\left[\log(e+\lambda)+(k+1)\log q\right]^2\\
&\leq \frac{C_q[\log(e+\lambda)]^2}{\sqrt{\lambda}}
\sum_{k=0}^{\infty}(k+1)^2q^{-\frac{k}{2}}\\
&\leq \frac{C_q[\log(e+\lambda)]^2}{\sqrt{\lambda}}.
\end{aligned}
\end{equation}

If $\beta>1$, then $\Phi_\beta(s)=\sqrt{1+s}$ and
\begin{equation}\label{eq4.25}
\sum_{k=0}^{\infty}\frac{\Phi_\beta(q^{k+1}\lambda)}{q^k\lambda}
\leq \frac{\sqrt{q+1}}{\sqrt{\lambda}}
    \sum_{k=0}^{\infty}q^{-\frac{k}{2}}
= \frac{\sqrt{q+1}}{(1-q^{-\frac{1}{2}})\sqrt{\lambda}}.
\end{equation}
Thus, when $\beta>\frac{1}{2}$, condition \eqref{eq4.5} holds and
\eqref{eq4.6} in Proposition \ref{pr4.1} gives \eqref{eq1.13}
for every $T>0$.
\end{proof}

\begin{proof}[Proof of Remark \ref{re1.3}]
Fix $0<T\leq1$ and retain the notation of the proof of Theorem \ref{th1.1}.
	By \eqref{eq3.2} and the bound
	$\log(e+\lambda)\leq C\sqrt{1+\lambda}$, we have
	\begin{equation}\label{eq4.26}
	\widehat\Phi_\beta(\lambda)
	=\Phi_\beta(\lambda)+\log(e+\lambda)
	\leq C\Phi_\beta(\lambda),
	\qquad \lambda\geq1.
	\end{equation}

Let $\lambda_*$ be as in the proof of Proposition~\ref{pr4.1}.
For any $\Lambda\geq\lambda_*$ satisfying $T_0(\Lambda)\leq T$,
we may take $C_{obs}=g_*(\Lambda)^{-1}$.
By \eqref{eq4.21}, \eqref{eq4.26}, and
$\log\Lambda\leq\log(e+\Lambda)$, this choice satisfies
	\begin{equation}\label{eq4.27}
		\log C_{obs}
		\leq
		C\left(1+\Phi_\beta(\Lambda)\right).
	\end{equation}

	By \eqref{eq4.11}, \eqref{eq4.17},
	and \eqref{eq4.26}, we have
	$$
	T_0(\Lambda)
	=
	K\sum_{k=0}^{\infty}
	\frac{\widehat\Phi_\beta(q^{k+1}\Lambda)}{q^k\Lambda}
	\leq
	C\sum_{k=0}^{\infty}
	\frac{\Phi_\beta(q^{k+1}\Lambda)}{q^k\Lambda}.
	$$

	For $\beta>\frac{1}{2}$ and $\lambda\geq1$,
	\eqref{eq4.23}, \eqref{eq4.24}, and
	\eqref{eq4.25} give
	\begin{equation}\label{eq4.28}
		\sum_{k=0}^{\infty}
		\frac{\Phi_\beta(q^{k+1}\lambda)}{q^k\lambda}
		\leq C
		\begin{cases}
			\lambda^{\frac{1}{2\beta}-1},
			& \frac{1}{2}<\beta<1,\\
			\lambda^{-\frac{1}{2}}[\log(e+\lambda)]^2,
			& \beta=1,\\
			\lambda^{-\frac{1}{2}},
			& \beta>1,
		\end{cases}
	\end{equation}
	where $C$ depends only on $q$ and $\beta$.

	If $\frac{1}{2}<\beta<1$, then \eqref{eq4.28} gives
	$T_0(\Lambda)\leq C\Lambda^{\frac{1}{2\beta}-1}$.
	Choosing
	$$
	\Lambda=\max\left\{\lambda_*,
	\left(\frac{C'}{T}\right)^{\frac{2\beta}{2\beta-1}}\right\}
	$$
	with $C'>0$ sufficiently large gives $T_0(\Lambda)\leq T$.
	Substituting this choice of $\Lambda$ into
	\eqref{eq4.27} and using
	$\Phi_\beta(\Lambda)\leq C\Lambda^{\frac{1}{2\beta}}$, we obtain
	\begin{equation}\label{eq4.29}
		\log C_{obs}\leq C\left(1+T^{-\frac{1}{2\beta-1}}\right).
	\end{equation}

	If $\beta=1$, then \eqref{eq4.28} gives
	$$
	T_0(\Lambda)\leq C\Lambda^{-\frac{1}{2}}[\log(e+\Lambda)]^2.
	$$
	Set $L_T=\log(e+T^{-1})$ and choose
	\begin{equation}
		\label{eq4.30}
		\Lambda=LT^{-2}L_T^4,
	\end{equation}
	where $L\geq\lambda_*$. Since $0<T\leq1$, we have
	$\Lambda\geq\lambda_*$ and $\log(e+\Lambda)\leq C(1+\log L)L_T$. Hence
	$$
	T_0(\Lambda)
	\leq \frac{CT}{\sqrt L}\left(\frac{\log(e+\Lambda)}{L_T}\right)^2
	\leq C\frac{(1+\log L)^2}{\sqrt L}T.
	$$
	Since $\frac{(1+\log L)^2}{\sqrt L}\to0$ as $L\to\infty$, we may fix $L$
	large enough that $T_0(\Lambda)\leq T$ for every $0<T\leq1$.
	With $L$ fixed, \eqref{eq3.2} and
	\eqref{eq4.30} give
	$\Phi_1(\Lambda)
	=\sqrt{1+\Lambda}[\log(e+\Lambda)]^2
	\leq CT^{-1}L_T^4$.
	Thus \eqref{eq4.27} yields
	\begin{equation}\label{eq4.31}
		\log C_{obs}
		\leq
		C\left(
		1+T^{-1}[\log(e+T^{-1})]^4
		\right).
	\end{equation}

	Finally, if $\beta>1$, then \eqref{eq4.28} gives
	$T_0(\Lambda)\leq C\Lambda^{-\frac{1}{2}}$.
	Taking
	$$
	\Lambda=\max\left\{\lambda_*,\left(\frac{C'}{T}\right)^2\right\}
	$$
	with $C'>0$
	sufficiently large gives $T_0(\Lambda)\leq T$.
	Since $\Phi_\beta(\Lambda)=(1+\Lambda)^{\frac{1}{2}}$,
	\eqref{eq4.27} gives
	$$
	\log C_{obs}\leq C(1+T^{-1}).
	$$
	This proves the short-time bound \eqref{eq1.14}.
\end{proof}

\bibliographystyle{plain}
\bibliography{heat}


\medskip

\noindent\begin{minipage}{\linewidth}
\small
\textit
School of Mathematics and Statistics, HNP-LAMA, Central South University\\
Changsha, Hunan 410083, P.R.\ China\\
\textit{Email:} \texttt{xieshiyu@csu.edu.cn}
\end{minipage}

\end{document}